\documentclass[letterpaper]{article}
\usepackage{amsmath,amsfonts,amssymb,amsthm,mathtools,bm}
\usepackage{tocloft}
\usepackage{comment}
\usepackage{xcolor}

\usepackage[hidelinks,bookmarksnumbered=true, pagebackref]{hyperref}
\hypersetup{pdftitle={Bulk universality for Erdős–Rényi graphs with diverging mean degree},pdfauthor={},pdfsubject={Local eigenvalue statistics of sparse random graphs},
  pdfkeywords={Erdős–Rényi graphs, bulk universality, eigenvector delocalization, loop equations}}

\usepackage{amsrefs}

\numberwithin{equation}{section}
\renewcommand{\epsilon}{\varepsilon}
\renewcommand{\leq}{\leqslant}
\renewcommand{\geq}{\geqslant}
\renewcommand{\le}{\leq}
\renewcommand{\ge}{\geq}

\newcommand*{\deq}{\mathrel{\vcenter{\baselineskip0.65ex \lineskiplimit0pt \hbox{.}\hbox{.}}}=}
\DeclareMathOperator{\re}{Re}
\DeclareMathOperator{\im}{Im}

\theoremstyle{plain}
\newtheorem{theorem}{Theorem}[section]
\newtheorem{proposition}[theorem]{Proposition}
\newtheorem{lemma}[theorem]{Lemma}
\theoremstyle{remark}
\newtheorem{remark}[theorem]{Remark}

\newcommand{\EE}{\mathbb E}
\newcommand{\PP}{\mathbb P}
\newcommand{\RR}{\mathbb R}
\newcommand{\CC}{\mathbb C}
\DeclareMathOperator{\tr}{Tr}

\newcommand{\scm}{m_{\rm sc}}
\newcommand{\HS}{\mathrm{HS}}
\newcommand{\TV}{\mathrm{TV}}
\newcommand{\one}{\mathbf 1}
\newcommand{\Om}{\Omega}
\newcommand{\dd}{\mathrm d}
\newcommand{\ee}{\mathrm e}
\newcommand{\ii}{\mathrm i}
\newcommand{\eps}{\varepsilon}

\makeatletter
\renewcommand{\section}{\@startsection{section}{1}{0mm}
  {-2\baselineskip}{\baselineskip}{\normalfont\large\scshape\centering}}
\renewcommand{\subsection}{\@startsection{subsection}{2}{0mm}
  {-\baselineskip}{0pt}{\normalfont\itshape}}
\makeatother
\renewcommand{\title}[1]{\thispagestyle{plain}\vspace*{-14pt}\vskip79pt
  {\centering\fontsize{13}{15}\bfseries\boldmath\selectfont #1\par}\vskip1em}
\renewenvironment{abstract}{\par\vspace*{6pt}\noindent
  \leftskip18pt\rightskip18pt\ignorespaces}{\par}
\newcommand{\keywords}[1]{\par\vspace*{8pt}%
  {\leftskip18pt\rightskip18pt\noindent{\itshape\small Keywords}\/: #1\par}\vskip-12pt}

\newcommand{\finishfrontmatter}[1]{\keywords{#1}\vspace{.5cm}\tableofcontents\newpage}
\begin{document}

\title{Bulk universality for Erd\H{o}s--R\'enyi graphs with diverging mean degree}

\vspace{1cm}

\begingroup
\centering
\newcommand{\authorentry}[3]{%
  \parbox[t]{.325\textwidth}{\centering
    {\normalfont\fontsize{10}{12}\selectfont #1\par}%
    \vspace{.05in}%
    {\normalfont\fontsize{8}{10}\itshape\selectfont #2\par
    \href{mailto:#3}{#3}\par}}}
\noindent
\authorentry{Paul Bourgade}{Courant Institute, NYU}{bourgade@cims.nyu.edu}\hfill
\authorentry{Giorgio Cipolloni}{University of Rome Tor Vergata}{cipolloni@axp.mat.uniroma2.it}\hfill
\authorentry{Joscha Henheik}{University of Oxford}{joscha.henheik@maths.ox.ac.uk}\par
\vspace{9pt}
\authorentry{Jiaoyang Huang}{Courant Institute, NYU}{jh4427@nyu.edu}%
\hspace{.045\textwidth}%
\authorentry{Antti Knowles}{University of Geneva}{antti.knowles@unige.ch}\par
\endgroup
\vspace{5pt}

\vspace{1cm}

\begin{abstract}\noindent
Let $A$ be the adjacency matrix of the Erd\H{o}s--R\'enyi graph $\mathbb{G}(N,p)$ on $N$ vertices with edge probability $0<p\le 1/2$ and  $Np$ diverging arbitrarily slowly. We show that the eigenvalues of $A$, rescaled around a randomly chosen bulk energy, converge in distribution to the $\mathrm{Sine}_1$ point process, by verifying the loop equation hierarchy criterion from \cite{BouHua2026}.  As a by-product of our proof, we establish averaged forms of a local law and eigenvector delocalization down to the optimal scale $\gg N^{-1}$.
\end{abstract}
\finishfrontmatter{Erd\H{o}s--R\'enyi graphs, bulk universality, eigenvector delocalization, loop equations.}

\section{Introduction and main results}\label{sec:introduction}
Let $A$ be the adjacency matrix of the Erd\H{o}s--R\'enyi graph $\mathbb{G}(N,p)$. We study the following question:
\begin{quote}
  \emph{How large must the expected degree $(N-1)p$ be for the local eigenvalue statistics of $A$ to agree with those of the Gaussian Orthogonal Ensemble\footnote{A GOE matrix is a real symmetric matrix with independent centered Gaussian entries on and above the diagonal, of variance $2/N$ on the diagonal and $1/N$ off the diagonal.} (GOE)?}
\end{quote}
At a fixed energy, a lower bound on the degree is in general needed; for instance, each isolated vertex contributes an eigenvalue at energy zero, and isolated vertices
exist with high probability when $Np\le(1-\eps)\log N$ for some fixed $\eps>0$; see Remark~\ref{rem:Obs} for more details. In this paper we prove that,
after averaging the energy over any fixed interval in the bulk of the spectrum, the GOE statistics
hold as soon as $Np\to\infty$ at an arbitrary rate.

\subsection{Main result.\ }
\label{sec:mainResult}
In the Erd\H{o}s--R\'enyi graph $\mathbb{G}(N,p)$, each pair of distinct vertices in $\{1, \dots, N\}$
is joined independently with probability $p$ \cites{Gil1959,ErdRen1959}.  Its adjacency matrix $A \in \{0,1\}^{N \times N}$  satisfies $A_{ii}=0$ and $A_{ji}=A_{ij}$, and $(A_{ij})_{i<j}$ are independent Bernoulli variables of
parameter $p$. We define the rescaled adjacency matrix
\begin{equation}\label{eqn:normalization}
 H\deq \frac{A}{\sqrt{Np(1-p)}},
\end{equation}
and abbreviate $d \deq Np$. We assume $0<p\equiv p_N\le\tfrac12$ with $d \to\infty$ as $N \to \infty$.
Each vertex has expected degree  $(N-1)p\sim d$, and the normalization in \eqref{eqn:normalization} is chosen so that
$\operatorname{Var}(H_{ij})=1/N$ for $i\ne j$. 

Let $\lambda_1\le\cdots\le\lambda_N$ denote the eigenvalues of $H$. As $d\to\infty$, their empirical measure converges to
the semicircle law \cite[Appendix A]{TraVuWan2013}, which has  density
\[
 \rho_{\rm sc}(E) \deq \frac{1}{2\pi}\sqrt{(4-E^2)_+}.
\]
We refer to a real spectral parameter $E$ as the \emph{energy}, and to the interval $(-2,2)$ as the \emph{bulk} of the spectrum. 

We suppose that $E$ is random, independent of $H$, with a fixed bounded density $f$ supported
in a compact interval $I\subset(-2,2)$.  The eigenvalues, rescaled around
$E$, define the point process
\begin{equation}\label{eqn:localProcess}
 \Xi_{N,E}\deq\sum_{\nu=1}^N\delta_{Na(E)(\lambda_\nu-E)},\ \ \  \mbox{where} \ \ \  a(E)\deq\pi\rho_{\rm sc}(E).
\end{equation}
We also denote by $\mathrm{Sine}_1$ the bulk point process of the GOE, whose microscopic correlation functions were computed by Mehta~\cite{Meh1971}.
In our convention, following \cite{BouHua2026}, the process $\mathrm{Sine}_1$ has intensity $1/\pi$.

\begin{theorem}[Bulk universality]\label{thm:main}
Let $0<p\le\frac12$ satisfy $Np\to\infty$, and let $E$ be a random energy independent of $H$ with density $f$. Then, as $N\to\infty$, the pair $(E,\Xi_{N,E})$ defined through \eqref{eqn:localProcess} converges in distribution to
$(E_\infty,\Xi)$, where $E_\infty$ has density $f$, $\Xi$ is a $\mathrm{Sine}_1$ point process, and $E_\infty$ and $\Xi$ are independent. 
\end{theorem}

\begin{remark}
    The same convergence also holds for the giant component of $\mathbb{G}(N,p)$, i.e.\ when restricting the sum in \eqref{eqn:localProcess} to eigenvalues associated with the giant component; see Remark
    \ref{rem:GiantComp}.
\end{remark}

Theorem~\ref{thm:main} states that for every bounded continuous function $F$ on the space of locally finite point measures on $\RR$  (equipped with the vague topology) and every continuous function $\chi$ on $I$,
\[
 \int_I\chi(E)\,\EE\bigl[F(\Xi_{N,E})\bigr]\,f(E)\,\dd E\to\Bigl(\int_I\chi(E)f(E)\,\dd E\Bigr)\,\EE [F(\Xi)].
\]
In particular, $\Xi_{N,E}$ converges in distribution to a $\mathrm{Sine}_1$ point process,  for any density $f$.  The fixed interval $I$ may be arbitrarily short.

\begin{remark}[Obstruction to fixed-energy universality]\label{rem:Obs}
For Wigner matrices, universality of local statistics in the bulk of the spectrum, in all symmetry classes, was also initially proved after energy averaging for smooth ensembles~\cite{ESY11}. Fixed-energy universality was first proved for the special complex Hermitian class with vanishing third moments~\cite{TV11}, and 
for general entry laws in both classes, universality was established for gaps at a fixed bulk index \cite{EY15} and finally at fixed bulk energy in \cite{BEYY16}.

For sparse enough graphs, fixed-energy GOE universality cannot hold without some algebraic restrictions on $E$ and $p$. This is due to finitely supported eigenvectors with deterministic eigenvalues. For example, when $d=\tfrac12\log N$, the
graph has $(1+{\rm o}(1))\sqrt N$ isolated vertices with high probability, each
contributing a zero eigenvalue of $H$. More generally, for each fixed nonzero bulk energy $E\in(-2,2)$, choose $p$
so that $k=Np(1-p)E^2$ is an integer and $d\to\infty$ with
$d={\rm o}(\sqrt{\log N})$. Then, with high probability, the graph contains
$N^{1-{\rm o}(1)}$ isolated $k$-stars. A $k$-star consists of a central vertex attached to $k$ leaves; it has the deterministic nonzero eigenvalues 
$\pm\sqrt{k}/\sqrt{Np(1-p)} = \pm |E|$. In fact, the same deterministic eigenvalues occur even if one restricts oneself to the giant component of the graph, because $k$-stars also occur in so-called tuning-fork pairs connected to the giant component. This shows that, if $d={\rm o}(\sqrt{\log N})$, the spectrum of the giant component contains an asymptotically dense set of deterministic eigenvalues, at each of which fixed-energy universality fails. We refer to \cite[Section 1.5]{AltDucKno2021} for a more detailed discussion. Hence averaging over the energy $E$ is necessary if $d$ grows slowly enough, as in Theorem~\ref{thm:main}.
\end{remark}

\begin{figure}[ht!]
\begin{center}
  \footnotesize
  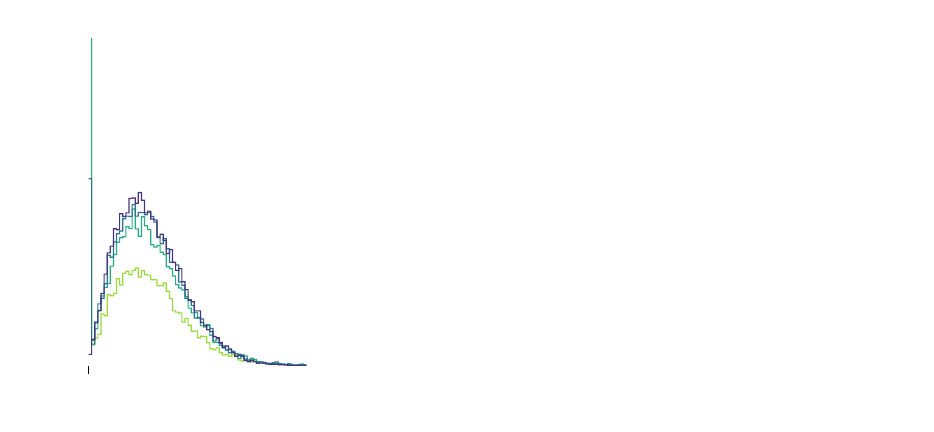
  \caption{A simulation of the bulk eigenvalue spacing statistics for $\mathbb{G}(N,p)$ with $d = Np$, computed from the gaps of $H$ between eigenvalues in $[-1,1]$. (a)~Histogram of the eigenvalue spacings, unfolded according to the eigenvalue density. For small $d$,
  degenerate eigenvalues produced by small connected components create an atom at $s=0$,
  visible as the truncated spikes at the origin. (Average over all gaps and 8 realizations, $N = 4000$.) (b)~Kolmogorov--Smirnov distance between the
  empirical distribution function of the gaps of $\mathbb{G}(N,p)$ and that of the GOE. The shaded band is the $5\%$--$95\%$ range of the
  same distance over independent GOEs. (c)~Mean ratio of consecutive gaps
  $\tilde r_i=\min(\lambda_{i+1}-\lambda_i,\lambda_i-\lambda_{i-1})/\max(\lambda_{i+1}-\lambda_i,\lambda_i-\lambda_{i-1})$. Note that this observable is independent of the
  unfolding. The horizontal lines are the GOE value $\approx 0.531$ and the Poisson value
  $2\log 2-1\approx 0.386$. }
  \label{fig:er-bulk-universality}
\end{center}
\end{figure}

\subsection{Related literature.\ }\label{sec:literature} In this section, we provide some background and discuss related literature. 
\\[1mm]
\noindent\emph{Universal random matrix statistics for random graphs.\
} The adjacency matrix of an Erd\H{o}s--R\'enyi graph  is block diagonal over the connected components. Its spectrum is
therefore the union of the spectra of the components, possibly with multiplicities. To see the effect
on local statistics, consider first $d=c$ with $c>0$ fixed. For $c\le 1$ the largest
component has ${\rm o}(N)$ vertices with high probability. For $c>1$ there is a unique
giant component, with $(\theta(c)+{\rm o}(1))N$ vertices, where $\theta(c)>0$ solves
$1-\theta=\ee^{-c\theta}$ \cite{ErdRen1960}. Even then, finite components occur with
positive density, and identical components contribute repeated eigenvalues. When
$d\to\infty$, the giant component contains $N-{\rm o}(N)$ vertices with high probability, yet the
remaining vertices can still affect the microscopic statistics at a prescribed energy,
as illustrated in Remark~\ref{rem:Obs}.

The universal GOE local statistics for the Erd\H{o}s--R\'enyi graph were first predicted
by Fyodorov and Mirlin in 1991,
using a supersymmetric approach, when the full spectrum is replaced by the contribution from the giant component
\cite{MirFyo1991}. Numerical studies found spacings consistent with Wigner's surmise in the
delocalized regime \cite{EvaEco1992} and with GOE statistics for the
Erd\H{o}s--R\'enyi graph with large mean degree and general, sparse, real networks \cite{PalVat2006}. We refer to Figure~\ref{fig:er-bulk-universality} for a numerical simulation of the bulk eigenvalue spacing statistics.

At fixed mean degree, early work studied the spectral density for signed edges
\cite{RodBra1988} and computed spectral moments and atoms for the unweighted graph
\cite{BauGol2001Moments}. 
The limiting empirical spectral measure is the expected spectral
measure of a Poisson$(c)$ Galton--Watson tree \cite{BorLel2010}.
This averaged measure has a nonzero nonatomic component if and only
if $c>1$ \cite{BorSenVir2017}. For sufficiently large fixed $c$,
almost every realization of the tree conditioned on survival has a
spectral measure with a nonzero absolutely continuous component
\cite{ArrBor2023}.
The limiting mass at zero was computed in \cite{BorLelSal2011}, confirming the prediction
in \cite{BauGol2001Transitions}.

For rigorous results on universal GOE eigenvalue statistics,  the first advances
required polynomial growth of the mean degree: 
  \cite{ErdKnoYauYin2013}    established a local semicircle law under a polylogarithmic lower bound
on $d$, and the companion paper \cite{ErdKnoYauYin2012} proved
energy-averaged bulk universality for $d\gg N^{2/3}$. Then
\cite{HuaLanYau2015} covered all degrees
$d\ge N^\delta$, with fixed, arbitrarily small
$\delta>0$. In this range, \cite{HuaLanYau2015} proved universality of the gaps at a
fixed bulk index and of the correlation functions averaged over energy
intervals of width $N^{-1+\eps}$, for arbitrarily small fixed
$\eps>0$. A short-time comparison, combined with the fixed-energy
theorem for Dyson Brownian motion \cite{LanSosYau2019},
also yields fixed-energy universality in the same range.  See, e.g., 
\cite{Hua2026} for more on these developments. More recently,
\cite[Theorem~1.2]{HenKno2026} reached polylogarithmic degrees
at fixed energy. They proved convergence to $\mathrm{Sine}_1$ at every
fixed $E\in(-2,2)$ whenever $d \gg (\log N)^2$.
The Bernoulli flow in \cite{HenKno2026} yields the local law that is needed to verify the microscopic
loop equations characterizing local GOE statistics \cite{BouHua2026}.  In this verification,
the lower bound on $d$ enters through the third-order remainder of a
cumulant expansion \cite[Remark~1.5 and Proposition~7.4]{HenKno2026}.
Theorem~\ref{thm:main} shows that, once the bulk energy is sampled
independently of the graph, the same limiting process appears for
arbitrarily slowly diverging $d$, even in the regime $1\ll d\ll\log N$,
where the graph is disconnected with high probability.

We remark that for a complex
Hermitian matrix with Gaussian weights on the edges of an Erd\H{o}s--R\'enyi graph with $d \gg 1$, the local
correlations of its characteristic polynomial agree with those of the GUE; see \cite{Afa2016}.

The edge eigenvalue statistics have also been studied in the literature. The Tracy--Widom limiting distribution was first derived in the regime $d\gg N^{2/3}$ in \cite{ErdKnoYauYin2012} and extended to $d\gg N^{1/3}$ in \cite{LeeSch2018}. A crossover from Tracy--Widom to Gaussian statistics around $d \sim N^{1/3}$ was established in \cite{HuaLanYau2020}, and in \cite{HeKno2021} these Gaussian statistics were extended from $d \gg N^{2/9}$ to $d \geq N^{\delta}$. Higher-order corrections to the Gaussian fluctuations were constructed in \cite{Lee2024}, and in \cite{HuaYau2022} it was shown that after these corrections are subtracted, one recovers the Tracy--Widom fluctuations for $d\geq N^{\delta}$. For $d \lesssim \log N$, Poisson statistics were shown in \cites{AltDucKno2023, HieMcK2023}.

Other random graph models have also
been studied extensively, in particular
random regular graphs, for which GOE bulk statistics were first proven for polynomially
growing degree \cite{BauHuaKnoYau2017} and later for polylogarithmic degree \cite{BouHua2026}. For every
fixed degree at least three and every fixed energy in the bulk of the Kesten--McKay limiting spectrum, the local convergence to $\mathrm{Sine}_1$ was shown in
\cites{HeHuaWan2026,OpenAI2026}.  Owing to the rigid constraint of fixed degrees, random regular graphs have a much simpler spectral structure at small densities than Erd\H{o}s--R\'enyi graphs. In particular, unlike in Erd\H{o}s--R\'enyi graphs, local spectral universality holds even in the regime of constant (expected) degree, and the numerous crossovers in the phase diagram of Erd\H{o}s--R\'enyi graphs in the region $1 \lesssim d \lesssim \log N$ are absent.
\\[1mm]
\noindent \emph{Loop equations.\
} Our proof of universality relies on verifying the \emph{loop equations} (also known as Schwinger--Dyson equations), which have a long history in the study of random matrices.
In particular,  Johansson introduced the first-order loop equation in the setting of $\beta$-ensembles to analyze macroscopic fluctuations \cite{Joh1998}, and a later analysis of the full hierarchy yielded an optimal local law \cite{BouModPai2022} down to the microscopic scale.
At the exact microscopic scale,  this hierarchy was instrumental at the spectral edge for the proof of Tracy--Widom fluctuations for fixed-degree random regular graphs \cite{HuaMcKYau2024}.
Our starting point in the bulk is the characterization result in
\cite{BouHua2026}, where the authors showed that for rational $\beta>0$ the microscopic hierarchy characterizes the limiting point process.
We apply this characterization at $\beta=1$.
\\[1mm]
\noindent \emph{Eigenvectors of Erd\H{o}s--R\'enyi graphs.\
} 
A key estimate in the proof of Theorem~\ref{thm:main} captures the natural $N^{-1/2}$ average scale of
$\ell^2$-normalized eigenvector entries of Erd\H{o}s--R\'enyi graphs as soon as $d \to \infty$ (see \eqref{eqn:largeCoordinateMass} below).
We close this section by reviewing previous results on eigenvectors of Erd\H{o}s--R\'enyi graphs: For $d\gg\log N$,
\cite{TraVuWan2013} answered a question posed in \cite{DekLeeLin2011} by showing that, with high probability, one can choose an orthonormal eigenbasis whose largest entry in absolute value is ${\rm o}(1)$. 
A local law subsequently yielded complete delocalization for $d\ge C\log N$ \cite{HeKnoMar2019}. The work \cite{HenKno2026} proved \emph{optimal delocalization} $\Vert u \Vert_\infty^2 \lesssim (\log N)/N$ in the bulk down to $d \gtrsim (\log N)^2$. 
For $d \lesssim \log N$ the eigenvalue location matters: On compact bulk intervals away from zero, complete delocalization holds down to $d \gtrsim \sqrt{\log N}$ \cite[Theorem~1.8]{AltDucKno2021}, while for $d\ge(1+\delta)\log N$ it holds throughout the bulk, including zero \cite{AltDucKno2022}. 

Conversely, for sparse enough graphs, localized eigenvectors are known to exist. For $d \lesssim \log N$, the existence of localized eigenvectors near the spectral edges and near zero was established in \cites{AltDucKno2021, AltDucKno2023, AltDucKno2024}. These results show the optimality of the conditions on the energy and on $d$ in the delocalization results of \cites{AltDucKno2021, AltDucKno2022}.

For $d\geq N^{\delta}$, the eigenvector fluctuations are also known: distinct coordinates of a bulk eigenvector, rescaled by $\sqrt{N}$, converge jointly to independent Gaussians \cite{BouHuaYau2017}.
Joint Gaussian limits also hold for projections of several bulk eigenvectors onto finitely many deterministic directions \cite{MarYau2022}.
Even when $d\to\infty$ arbitrarily slowly, a bound on the largest coordinate survives for most eigenvectors. Indeed, as shown in \cite{JunLee2018}, for each $\eps>0$, one can almost surely choose an orthonormal eigenbasis in which only ${\rm o}(N)$ vectors satisfy $\lVert u\rVert_\infty>\eps$.
Our sampling argument, however, requires a novel estimate on the total mass carried by coordinates large compared with $N^{-1/2}$; see \eqref{eqn:largeCoordinateMass} below.

\subsection{An averaged local semicircle law.\ }\label{sec:averagedLaw}
The proof of Theorem~\ref{thm:main} uses an averaged local semicircle law at height
$\sqrt d/N$ (Proposition~\ref{prop:initialLocalLaw}) and eigenvector estimates (see \eqref{eqn:largeCoordinateMass}).
Together, these 
also yield a local law at every height $\eta\equiv\eta_N\to0$ such that
$N\eta\to\infty$. To state it, we first define
\[G(z)\deq(H - z)^{-1}, \qquad\quad m_N(z)\deq\frac{1}{N}\tr G(z)=\frac{1}{N}\sum_{\nu=1}^N\frac{1}{\lambda_\nu-z},\] 
the Green function of $H$ and the Stieltjes transform of its empirical spectral measure, respectively. The Stieltjes transform $\scm$ of the semicircle law is the unique solution of
$m^2+zm+1=0$ in the upper half-plane. Its boundary value in the bulk $(-2,2)$ is $\gamma(E)=-E/2+\ii a(E)$.

\begin{theorem}[Averaged local semicircle law]\label{thm:averagedLaw}
Assume \eqref{eqn:normalization} and take $E$ as in Theorem~\ref{thm:main}. Let
$\eta=\eta_N\to0$ with $N\eta\to\infty$, and let $j$ be a uniform vertex independent of $(H,E)$. Then
the following convergence holds in probability as $N\to\infty$:
\begin{equation}\label{eqn:averagedLaw}
 m_N(E+\ii\eta)-\gamma(E)\to 0,\qquad\quad G_{jj}(E+\ii\eta)-\gamma(E)\to 0.
\end{equation}
Moreover,
\begin{equation}\label{eqn:integratedDiagonalLaw}
 \EE\frac1N\sum_{j=1}^N\int_\RR\bigl|\im G_{jj}(E+\ii\eta)-a(E)\bigr|\,\dd E\to0 .
\end{equation}
\end{theorem}

The quantity $\pi^{-1}\im m_N(E+\ii\eta)$ is the empirical spectral measure convolved with the Poisson
kernel of width $\eta$. 
Replacing $m_N$ by $G_{jj}$ gives the same convolution for the spectral measure of
vertex $j$. 

For arbitrary $d\to\infty$,
\cite[Corollary 2.3 and Remark 2.4]{TraVuWan2013} obtained
concentration of eigenvalue counts on deterministic intervals, allowing intervals of length of order $d^{-1/8}(\log d)^{1/4}$.  Averaging over
$E$ in \eqref{eqn:averagedLaw} identifies the eigenvalue count for intervals on any scale $\eta_N$ above the microscopic scale. 

\subsection{Idea of the proof.\ }\label{sec:proofIdea}
We first give a high-level description of the proof. Section~\ref{sec:strategy} will give more details and heuristics. 

Write $a=a(E)=\pi\rho_{\rm sc}(E)$ and let
\begin{equation*}
s_N(w) \deq \frac{m_N(E+w/(Na))+E/2}{a}.
\end{equation*}
The criterion of
\cite[Theorem~1.9]{BouHua2026} identifies the bulk limit from the approximate loop
equations. In our normalization the hierarchy at $\beta=1$ takes the following
form. There are events $\Om_N$ of probability tending to one such that, for
every $r\ge1$ and $w_1,\ldots,w_r$ in a compact subset of $\CC\setminus\RR$,
\begin{equation}\label{eqn:approximateHierarchy}
 \EE\bigg[\one_{\Om_N}\bigg\{
 \big(1+s_N(w_1)^2+s_N'(w_1)\big)\prod_{j=2}^r s_N(w_j)
+2\sum_{j=2}^r
 \bigg(\partial_{w_j}\frac{s_N(w_1)-s_N(w_j)}{w_1-w_j}\bigg)
 \prod_{\substack{2\le\ell\le r\\\ell\ne j}}s_N(w_\ell)
 \bigg\}\bigg]={\rm o}(1),
\end{equation}
uniformly in the spectral parameters. Empty products equal one, and coincident
arguments are interpreted by continuity. In particular, the first equation ($r = 1$) is
$\EE[\one_{\Om_N}(1+s_N(w)^2+s_N'(w))]={\rm o}(1)$.

Our derivation of \eqref{eqn:approximateHierarchy} is based on the following idea. We sample $k$ vertices $j_1,\ldots,j_k$ uniformly without replacement, independently of the graph and of the energy. Let $U=(e_{j_1},\ldots,e_{j_k})$ be
the $N\times k$ matrix whose columns are the corresponding coordinate vectors. We consider the $k\times k$ block $U^\top G(E)U=(G_{j_hj_{h'}}(E))_{h,h'=1}^k$ of the Green function at the real energy $E$. The proof has three ingredients.
\begin{enumerate}
\item \emph{An eigenvector estimate.} As a key a priori estimate for both steps (ii) and (iii) below,  on average the large coordinates of the bulk eigenvectors carry negligible $\ell^2$-mass; see \eqref{eqn:largeCoordinateMass}. In (ii) it
yields the Lindeberg condition for the central limit theorem, and in (iii) it controls the fluctuations of the sampled scalar products. The same eigenvector estimate is instrumental in the proof of Theorem~\ref{thm:averagedLaw}.
\item \emph{Loop equations for the block, at fixed $k$.} Removing one of the sampled vertices from the graph leaves a principal minor of $H$ that is independent of the row of $H$ indexed by the removed vertex.
After centering and normalization, the projections of this row onto the eigenvectors of the minor whose eigenvalues are close to $E$ are asymptotically Gaussian as $N\to\infty$. As a consequence, the $k\times k$ matrix obtained by evaluating the Green function of the minor on this row and on the $k-1$ remaining coordinate vectors (the matrix $K_-$ of Section~\ref{sec:twoRotations}) is
asymptotically invariant under the rotations that mix these $k$ vectors. The Schur complement formula, which adds the vertex back, transports such a rotation to a variation of the block $U^\top G(E)U$. One part of this variation is a conjugation
of the block by a rotation, which does not contribute in expectation because the law of the block is itself asymptotically invariant under such conjugations. The other part yields the loop equations for a function $t_k$ of the block, defined in \eqref{eqn:sampledTransform}, which plays the role of the Stieltjes transform $s_N$, with an
error of order $1/k$ after taking $N\to\infty$.
\item \emph{From the block to the eigenvalues.} As in the previous step, we consider $t_k(w)$, 
the analog of $s_N(w)$ formed from the sampled block $U^\top G(E)U$, as
defined in \eqref{eqn:sampledTransform} below. We show that $t_k-s_N\to0$
in probability,
locally uniformly in the spectral parameters, as $N\to\infty$ and then
$k\to\infty$. For eigenvalues in a microscopic window around $E$, the
comparison relies on the fact that the rescaled sampled coordinates
approximately preserve the scalar products of the corresponding
eigenvectors.
For the remaining eigenvalues, it suffices to compare
the average of $G_{jj}(E)$ over the sampled vertices with the full
normalized trace, as in Lemma~\ref{lem:sampledTrace} below. 
\end{enumerate}

The block $U^\top G(E)U$ at a real energy occurs in scattering theory as the Wigner reaction
matrix, up to a sign. Its law in fixed dimension was computed for a class of unitarily invariant
ensembles in \cite{FyoKhoNoc2013}, following \cite{Bro1995}. For random regular graphs,
\cite[Section~3]{HeHuaWan2026} compressed the Green function to two switching
directions and conjugated a rotation by an edge switching to obtain loop equations.
In \cite{OpenAI2026} the limit of large graph size is taken before increasing the number of
sampled pairs of edges. Here we sample vertices and use the Schur complement formula to
add one of them back. A Gaussian comparison for a row that is independent of a minor also appears
in the study of the minors of Wigner matrices \cite[Sections~3 and~4]{Hua2022}. For the sampling step itself, uniform row
sampling of a matrix with orthonormal columns is studied in \cite{IpsWen2014}, and the recovery
of the spectrum of a fixed kernel from sampled entries in \cite{KolGin2000}. In our
application the kernel $G(E)$ depends on $N$ and has poles at the eigenvalues of
$H$. An earlier use of the eigenvector mass to recover local statistics from a
block appears in the mean-field reduction for band matrices \cite{BouErdYauYin2017}.

\medskip

\noindent\emph{Acknowledgments.\ }
Paul Bourgade acknowledges support from NSF grant DMS-2348202. 
Giorgio Cipolloni acknowledges funding from the Italian Ministry of University and Research (MUR) - Fondo Italiano per la Scienza (FIS3) - 2024 Call (FIS-2024-07468), project UBLOCO, CUP F53C25000940001, and from the MUR Excellence Department Project MatMod@TOV awarded to the Department of Mathematics, University of Rome Tor Vergata, CUP E83C23000330006. Giorgio Cipolloni also thanks UMI (Unione Matematica Italiana), INdAM (Istituto Nazionale di Alta Matematica ``Francesco Severi''), and the group GNFM.
Jiaoyang Huang was partially supported by NSF grant DMS-2337795 and a Sloan Research Fellowship.
Antti Knowles acknowledges funding from the European Research Council (ERC) and
the Swiss State Secretariat for Education, Research and Innovation (SERI) through the consolidator
grant ProbQuant, as well as funding from the Swiss National Science Foundation through the NCCR
SwissMAP grant.

\medskip

\noindent\emph{Use of AI.\ }We began working on bulk universality for
Erd\H{o}s--R\'enyi graphs with diverging mean degree when the characterization in
\cite{BouHua2026} was announced. We pursued energy averaging and truncation, and had
not completed a proof when we asked GPT-Astra~6.2 to work on
the problem. The LLM completed the argument by introducing the idea of
sampling $k$ vertices and restricting the Green function to those vertices. This
idea came entirely from the model. We then worked with the model to write the
paper and check the proof. We used Claude Opus 5.5 for proofreading and for generating Figure~\ref{fig:er-bulk-universality}.

\section{Proof strategy}\label{sec:strategy}
As explained in Section~\ref{sec:proofIdea}, the proof of Theorem~\ref{thm:main} consists in verifying the loop equations \eqref{eqn:approximateHierarchy} for the function $s_N$.  Instead of working with $s_N$ directly, we restrict the Green
function $G(E)$ to $k$ uniformly sampled vertices. On the one hand, as $N\to\infty$ with $k$ fixed, this $k\times k$ block and the block $K_-$ constructed after deleting the last sampled vertex
are asymptotically invariant under orthogonal conjugation (see Section~\ref{sec:twoRotations} below), a symmetry
we use to derive loop equations for a function $t_k$ of the original block.
On the other hand, the block retains the information about the eigenvalues near
$E$ because, after rescaling, the sampled coordinates approximately preserve
the scalar products of the corresponding eigenvectors. As a consequence, $t_k$ is close to $s_N$ when $k$ is large, and the loop equations are transferred to $s_N$ by letting $k\to\infty$ after $N\to\infty$. Both facts rely on a new estimate on the
bulk eigenvectors, which we present first. In this section we describe these three ingredients and indicate where they are proved. Throughout, $\lambda_1\le\cdots\le\lambda_N$ are the eigenvalues of $H$ and $\{u_\nu\}_{\nu=1}^N$ is a real orthonormal eigenbasis. 

\subsection{The mass on large coordinates.\ }\label{sec:massCutoff}
For a uniformly sampled vertex $i$, the quantity $N|u_\nu(i)|^2$ has
mean one. Our sampling argument requires control of how much of this
mean comes from large values. Fix a compact interval $J\subset(-2,2)$
containing $I$, the support of the density of $E$, in its interior. For each $T>0$, let
$h_\nu(T)$ denote the mass that $u_\nu$ assigns to coordinates above
the threshold $(T/N)^{1/2}$ in absolute value. In Proposition~\ref{prop:eigenvectorMass} below, we prove that this mass
vanishes on average in the bulk as $T\to\infty$:
\begin{equation}\label{eqn:largeCoordinateMass}
 h_\nu(T)\deq\sum_{i=1}^N |u_\nu(i)|^2\one_{\{N|u_\nu(i)|^2>T\}},
 \qquad\quad
 \lim_{T\to\infty}\limsup_{N\to\infty}
 \frac1N\EE\sum_{\lambda_\nu\in J}h_\nu(T)=0 .
\end{equation}
Note that the average over eigenvectors is important here: A coordinate vector
supported on an isolated vertex has $h_\nu(T)=1$ for $T<N$, but even
when $0\in J$ this vector contributes only $1/N$ to the average.

There are two scales in the proof of \eqref{eqn:largeCoordinateMass}. We first fix the
spectral height $\eta_*=\sqrt d/N$ and use it to estimate the mass above the
coordinate cutoff $N|u_\nu(i)|^2>d^{3/4}$. At this height the contribution of
such a coordinate to $g_i(E)=\im G_{ii}(E+\ii\eta_*)$ is bigger than $d^{1/4}/2$
for any $E$ with $|E-\lambda_\nu|\le\eta_*$, and its integral over $|E-\lambda_\nu|\le\eta_*$ is
$\pi|u_\nu(i)|^2/2$. Let $J'$ be a compact bulk interval containing $J$ in
its interior. Summing the positive contributions gives
\begin{equation}
\label{eqn:desboundintro}
 \frac1N\EE\sum_{\lambda_\nu\in J}h_\nu(d^{3/4})
 \le \frac{2}{\pi N}\EE\sum_i\int_{J'}
 g_i(E)\one_{\{g_i(E)>d^{1/4}/2\}}\,\dd E={\rm o}(1).
 \end{equation}
Indeed, $a$ is bounded, so on the set $\{g_i(E)>d^{1/4}/2\}$ we have  $g_i\le2|g_i-a|$ for large
$N$. Then, the local law in Proposition~\ref{prop:initialLocalLaw}, specifically \eqref{eqn:initialDiagonalLaw} with the energy
uniform on $J'$, gives $N^{-1}\EE\sum_i\int_{J'}|g_i(E)-a(E)|\,\dd E={\rm o}(1)$, which, in turn, yields~\eqref{eqn:desboundintro}.

Starting from $T=d^{3/4}$, we then repeatedly lower the \emph{coordinate cutoff} from $T$ to $T/2$. This adds only
the mass of coordinates satisfying $T/2<N|u_\nu(i)|^2\le T$. To
estimate this mass, we divide $J$ into windows of width comparable to
$T^{1/4}/N$. Consider one such window $I_E=[E-\eta,E+\eta]$ and let
$P\deq\one_{I_E}(H)$. If $P_{ii}\le T/(2N)$, then every eigenvector in
this window satisfies $N|u_\nu(i)|^2\le T/2$, so the window adds no
mass at vertex $i$.

To bound $P_{ii}$, let $G^{(i)}$ be the Green function of the minor
obtained by deleting $i$, and let $b_i$ be the deleted column without
its diagonal entry. At $z=E+\ii\eta$, spectral decomposition
and the Schur complement formula give
\[
 P_{ii}=\sum_{\lambda_\nu\in I_E}|u_\nu(i)|^2
 \le 2\eta\,\im G_{ii}(z)
 \le \frac{2\eta}{\eta+\langle b_i,\im G^{(i)}(z)b_i\rangle}.
\]
Thus the window $I_E$ can add mass at $i$ only if
$\langle b_i,\im G^{(i)}(z)b_i\rangle<4N\eta/T$.

 The difficulty is that the edges from $i$ may miss the few vertices that carry the most
spectral mass. We show that, except on intervals of small total
contribution, enough mass is spread over the other vertices. Since
the neighbors of $i$ are chosen independently of the minor, this makes
it unlikely that the quadratic form is small. As a result, lowering
the cutoff from $T$ to $T/2$ adds only ${\rm O}(T^{-1/12})$ mass
on average over the graph and its bulk eigenvectors, i.e.
\[
 \frac1N\EE\sum_{\lambda_\nu\in J}
 \bigl(h_\nu(T/2)-h_\nu(T)\bigr)\le C_J T^{-1/12}.
\]
Summing the dyadic errors
from the initial scale $d^{3/4}$ down to a fixed cutoff $T$ gives ${\rm O}(T^{-1/12})$.
Letting $T\to\infty$ yields \eqref{eqn:largeCoordinateMass}. The full proof is presented in Section~\ref{sec:largeCoordinates}.

Finally, independence of $E$ turns the bulk average in
\eqref{eqn:largeCoordinateMass} into an estimate for the eigenvectors
near the sampled energy. Let $W_L=\{\nu:N|\lambda_\nu-E|\le L\}$.
Conditionally on $H$, an index $\nu$ belongs to $W_L$ precisely when
$E$ lies within $L/N$ of $\lambda_\nu$, an event of probability at most
$2L\|f\|_\infty/N$. Summing over $\nu$ gives
$\EE|W_L|\le 2L\|f\|_\infty$, so $|W_L|$ is tight for fixed $L$.
Moreover, for all sufficiently large $N$, only eigenvalues in $J$ can
belong to $W_L$. Weighting the same probability bound by $h_\nu(T)$
and summing gives
\[
 \EE\sum_{\nu\in W_L}h_\nu(T)
 \le 2L\|f\|_\infty\,\frac1N
       \EE\sum_{\lambda_\nu\in J}h_\nu(T).
\]
Thus the expected mass on large coordinates, summed over the
eigenvectors in $W_L$, vanishes as $N\to\infty$ and then $T\to\infty$.

We use this estimate both to approximate scalar products by sampling
coordinates and to prove a central limit theorem for the projections
of a centered incident column $b$. For the latter application, take
$(\lambda_\nu,u_\nu)$ to be the eigenpairs of the minor, for which the
same estimate holds. Conditionally on the minor and $E$, we may write
the vector of projections as a sum over vertices,
\[
 \bigl(\sqrt N\,u_\nu^\top b\bigr)_{\nu\in W_L}
 =\sum_i \sqrt N\,b_i\bigl(u_\nu(i)\bigr)_{\nu\in W_L}
\]
where the summands are independent and centered. Since $N\EE b_i^2=1$,
orthonormality gives that the vector $ \bigl(\sqrt N\,u_\nu^\top b\bigr)_{\nu\in W_L}$ has identity covariance. 

To check the Lindeberg condition, we first restrict to $|W_L|\le m$,
at a probability cost of at most $2L\|f\|_\infty/m$. In each summand
we retain the coordinates with $N|u_\nu(i)|^2\le T$. There are at most
$m$ such coordinates, so the retained part has norm at most
\[
  \left\|\sqrt N\,b_i
  \bigl(u_\nu(i)\mathbf 1_{\{N|u_\nu(i)|^2\le T\}}\bigr)_{\nu\in W_L}
  \right\|_2 \le |b_i|\sqrt{mT}\le\sqrt{mT/d}.
\]
For fixed $m,T$, this is smaller than $\epsilon/2$ for all large
$N$. Hence, whenever a summand has norm greater than $\epsilon$,
its discarded part accounts for at least half its norm. The sum over
$i$ of the conditional second moments of the discarded parts is exactly
$\sum_{\nu\in W_L}h_\nu(T)$, since $N\EE b_i^2=1$. The preceding
window estimate therefore gives the Lindeberg condition, and tightness
of $|W_L|$ allows us to let $m\to\infty$.

For $k$ independent centered incident columns, the resulting Gaussian
approximation is a $|W_L|\times k$ array of independent standard
Gaussians. Its law is invariant under rotations of the $k$ columns.
We use this invariance in Section~\ref{sec:twoRotations} to derive
identities for $t_k$, and the scalar-product estimate to transfer
them to $s_N$.

\subsection{Recovering the local eigenvalues.\ }\label{sec:localEigenvalues}
Write $a\deq a(E)$, $\alpha\deq E/2$ and $x_\nu\deq Na(\lambda_\nu-E)$. The Stieltjes transform of the rescaled eigenvalue measure $\Xi_{N,E}$ in \eqref{eqn:localProcess}
appears naturally in the microscopic rescaling of $m_N$. Indeed,
\begin{equation}\label{eqn:microscopicTrace}
 s_N(w)=\frac{m_N(E+w/(Na))+\alpha}{a}
       =\frac{\alpha}{a}+\sum_{\nu=1}^{N}\frac{1}{x_\nu-w}.
\end{equation}
Let $U=(e_{j_1},\ldots,e_{j_k})$, where the vertices $j_1,\dots, j_k$ are sampled uniformly without replacement and
independently of $(H,E)$. Since $E$ has a density, $G(E)$ exists almost surely. We now define the analog $t_k$ of $s_N$ via
\begin{equation}\label{eqn:sampledTransform}
 A_k\deq\frac{U^\top G(E)U+\alpha I_k}{ka},\qquad\quad
 R_w\deq A_k(I_k-wA_k)^{-1},\qquad\quad t_k(w)\deq\tr R_w .
\end{equation}
To see why we use this particular
transform, set $v_\nu=\sqrt{N/k}\,U^\top u_\nu$. Then, apart from a scalar matrix shift, $A_k$ is the sum of
$x_\nu^{-1}v_\nu v_\nu^\top$. If we keep only the terms in $W_L$ and their vectors $v_\nu$ are
orthonormal, the nonzero eigenvalues of this sum are exactly the $x_\nu^{-1}$ in the window.
The map $u\mapsto u/(1-wu)$ sends each such eigenvalue to $(x_\nu-w)^{-1}$.

To see how accurately the sampled coordinates preserve scalar products,
fix $\mu,\nu\in W_L$ and condition on $H$ and $E$. Writing
$X(j)=Nu_\mu(j)u_\nu(j)$, we have
\[
 v_\mu^\top v_\nu=\frac1k\sum_{\ell=1}^k X(j_\ell),
 \qquad
 \EE_U[v_\mu^\top v_\nu]
 =\sum_{j=1}^N u_\mu(j)u_\nu(j)=\delta_{\mu\nu}.
\]
To estimate the fluctuation, set $X^{(T)}(j)=X(j)$ if $|u_\mu(j)|^2,|u_\nu(j)|^2\leq T/N$, and set $X^{(T)}(j)=0$ otherwise.
For a uniform vertex $j$, Cauchy--Schwarz and the normalization of
the eigenvectors give
\[
 \EE_j|X(j)-X^{(T)}(j)|
 \le \sqrt{h_\mu(T)}+\sqrt{h_\nu(T)},\qquad
 \EE_j|X^{(T)}(j)|^2\le T.
\]
The first bound controls both the expected absolute contribution of
the discarded terms and the change in the mean caused by truncation.
Since the vertices are sampled without replacement, the truncated
sample average has variance at most $T/k$. Hence
\[
 \EE_U|v_\mu^\top v_\nu-\delta_{\mu\nu}|
 \le \sqrt{T/k}+2\sqrt{h_\mu(T)}+2\sqrt{h_\nu(T)}.
\]
For fixed $L$, the number of indices in $W_L$ is tight, and
$\EE\sum_{\nu\in W_L}h_\nu(T)$ vanishes as $N\to\infty$ and then
$T\to\infty$. Applying the last bound at fixed $T$ and then removing
the cutoff shows that the Gram matrix
$\Gamma_L=(v_\mu^\top v_\nu)_{\mu,\nu\in W_L}$ approaches the identity
in probability as $N\to\infty$ and then $k\to\infty$; see Lemma~\ref{lem:windowGram}.

To compare $t_k(w)$ and $s_N(w)$, we first consider $w=0$. By definition,
\[
 t_k(0)-s_N(0)
 =\frac1a\left(\frac1k\sum_{\ell=1}^k G_{j_\ell j_\ell}(E)-m_N(E)\right).
\]
Lemma~\ref{lem:sampledTrace} shows that this difference tends to zero
in probability as $N\to\infty$ and then $k\to\infty$. In
Section~\ref{sec:sampledDiagonal}, we deduce this lemma from a weighted
sampling estimate based on \eqref{eqn:largeCoordinateMass}. We note that \eqref{eqn:largeCoordinateMass} also enters the proof of Theorem~\ref{thm:averagedLaw}, where we use the Schur complement formula and sampling of vertices to obtain an approximate semicircle equation. 

It remains to compare $t_k(w)-t_k(0)$ and $s_N(w)-s_N(0)$. Here, the Gram matrix $\Gamma_L$ allows us to control the contribution of $W_L$ to
$A_k$, namely $\sum_{\nu\in W_L}x_\nu^{-1}v_\nu v_\nu^\top$. If
$\Gamma_L=I$, the vectors $v_\nu$ are orthonormal, so this matrix has
eigenvalue $x_\nu^{-1}$ in direction $v_\nu$ and vanishes on their
orthogonal complement. Its trace increment therefore agrees exactly
with the scalar increment restricted to $W_L$. As explained above, for fixed $L$,
Lemma~\ref{lem:windowGram} gives $\Gamma_L\to I$ in probability as
$N\to\infty$ and then $k\to\infty$, which makes the error in this
comparison vanish. To control the remaining indices outside $W_L$, observe that
for every compact $K\subset\CC\setminus\RR$,
\[
 \sup_{w\in K}\left|\frac{u}{1-wu}-u\right|
 =\sup_{w\in K}\left|\frac{wu^2}{1-wu}\right|
 \le C_K u^2,\qquad u\in\RR.
\]
Taking $u=x_\nu^{-1}$, the expected absolute contribution from outside
$W_L$ to the scalar increment is thus at most
$C_K\EE\sum_{\nu\notin W_L}|x_\nu|^{-2}\le C_K/L$, uniformly in $w\in K$.
 Letting
$L\to\infty$ and adding the comparison at $w=0$ gives, for every
$\eps>0$,
\begin{equation}\label{eqn:traceApproximation}
 \lim_{k\to\infty}\limsup_{N\to\infty}
 \PP \biggl(\sup_{w\in K}|t_k(w)-s_N(w)|>\eps\biggr)=0 .
\end{equation}
We next use the orthogonal symmetries of the sampled blocks to derive
loop equations for $t_k$, which \eqref{eqn:traceApproximation} will
allow us to transfer to $s_N$.

\subsection{From orthogonal symmetry to the loop equations.\ }\label{sec:twoRotations}

Fix $k\ge2$. In the following, we use two consequences of the Gaussian comparison (see Lemmas~\ref{lem:gaussianComparison} and~\ref{lem:blockInvariance} below) establishing orthogonal invariance. 
\\[1mm]
\noindent\emph{Rotation on the sampled vertices.}
Delete all $k$ sampled vertices. Write $G_c$ for the Green function of
the remaining minor at $E$, $X$ for its $k$ incident columns, and
$H_0\deq U^\top H U$. The sampled block and its limiting symmetry are
\[
 K_+\deq U^\top G(E)U=(H_0-EI_k-X^\top G_cX)^{-1},
 \qquad (E,K_+)\stackrel{\mathrm d}{\sim}(E,OK_+O^\top),
 \quad O\in O(k), 
\]
where here and in the following $\stackrel{\mathrm d}{\sim}$ denotes
equality in law in every subsequential limit as $N\to\infty$. 

The formula for $K_+$ is the Schur complement, and $\|H_0\|\le k/\sqrt{Np(1-p)}\to0$.
To justify the above invariance, note that on the eigenvectors of the minor near $E$,
the projections of the centered columns, multiplied by $\sqrt N$, are
asymptotically independent standard Gaussians. Their Gaussian law is
invariant under rotations of the $k$ columns. Eigenvalues farther from
$E$ contribute a scalar multiple of $I_k$ up to an error vanishing as
the window grows. 
\\[1mm]
\noindent\emph{Rotation after deleting one vertex.}
Now delete only $j_k$ and denote by $H^{(j_k)}$ the matrix obtained from $H$ by removing its $j_k$-th row and column. Write $G_0\deq(H^{(j_k)}-EI)^{-1}$, let $U_0$
consist of the first $k-1$ sampled coordinate vectors in this minor,
and let $b$ be the incident column of $j_k$. Then,
\[
 K_-\deq[U_0,b]^\top G_0[U_0,b],
 \qquad (E,K_-)\stackrel{\mathrm d}{\sim}(E,OK_-O^\top),
 \quad O\in O(k).
\]
To prove this invariance, Lemma~\ref{lem:blockInvariance} uses \eqref{eqn:largeCoordinateMass} for the minor to compare
$b$ with a vector of independent signs on $B$ uniformly sampled sites,
normalized to have asymptotic norm one. For fixed $B$, these sites are disjoint from those of $U_0$
with probability tending to one. The unit vector in the signed
direction and the $k-1$ coordinate vectors are then orthonormal.
Every rotation of their span extends to a rotation of the full
$B+k-1$ coordinate block in the minor, to which the invariance proved
for $K_+$ applies. Letting $N\to\infty$ and then $B\to\infty$ transfers
this invariance to $(E,K_-)$.
\\[1mm]
\noindent\emph{Differentiating after reattachment.}
The Schur complement formula (see \eqref{eqn:schurTransform} below) reconstructs $K_+$ from $K_-$ and $E$.
Fix $1\le h<k$ and rotate $K_-$ in the $(h,k)$-plane before reattaching
$j_k$. This mixes the sampled coordinate $e_{j_h}$ with the incident
column $b$. The key observation is that reattachment does not commute
with this rotation, as the Schur complement singles out the last coordinate.
Set $J_0\deq e_he_k^\top-e_ke_h^\top$, $S\deq e_he_k^\top+e_ke_h^\top$,
and $D_w\deq I_k+wR_w$. For the rotation $O_t=\exp(tJ_0)$, \eqref{eqn:resolventDerivative} gives
\[
 \dot R_w=\alpha[J_0,R_w]+ka\,\mathcal D_SR_w,\qquad
 \mathcal D_S R_w=R_wSR_w+k^{-2}D_wSD_w,
\]
where $\mathcal D_S$ is a directional derivative 
defined in Section~\ref{sec:rotationDerivative}. In any subsequential limit as $N \to \infty$ at fixed $k$, the invariance of $(E,K_-)$ gives
$\EE[\dot F/(ka)]=0$ for every polynomial $F$ in the entries of finitely many
matrices $R_w$ obtained after reattachment. The commutator $[J_0,R_w]$
is precisely the derivative of $O_tR_wO_t^\top$ at $t=0$.
Its contribution therefore vanishes by the invariance of $(E,K_+)$,
since its weight $\alpha/(ka)$ depends only on $E$. We are left with
\begin{equation}\label{eqn:DS}
\EE\,\mathcal D_SF=0,
\end{equation} where $\mathcal D_S$ acts by the product rule.
By orthogonal conjugation and linearity, this holds for every traceless symmetric $S$.

To derive the first loop equation, we choose 
$F=\operatorname{Tr}(SR_w)$. Summing over an orthonormal basis
$\mathcal B$ of traceless symmetric matrices for the trace inner product
amounts to taking the orthogonal projection onto this space. In particular,
for any symmetric $X$,
\[
 2\sum_{S\in\mathcal B}\operatorname{Tr}(SXSX)
 =(\operatorname{Tr}X)^2+(1-2/k)\operatorname{Tr}X^2.
\]
Applying this identity to $X=R_w$ and $X=k^{-1}D_w$, and recalling that
\[
 \operatorname{Tr}R_w^2=t_k'(w),\qquad\quad
 k^{-1}\operatorname{Tr}D_w=1+k^{-1}wt_k(w),
\]
we obtain from \eqref{eqn:DS} the first loop equation
\[
 \EE\big[1+t_k(w)^2+t_k'(w)\big]={\rm O}(k^{-1}).
\]
To obtain the full hierarchy, we simply multiply the previous test function
by $\prod_{j=2}^r t_k(w_j)$, with $w=w_1$.
When $\mathcal D_S$ acts on $t_k(v)$, $v=w_j$, after summing over $S$ and multiplying by two, the
leading term is
\[
 2\operatorname{Tr}(R_wR_v^2)
 =2\partial_v\frac{t_k(w)-t_k(v)}{w-v}.
\]
This gives \eqref{eqn:approximateHierarchy} for $t_k$ up to an error
of order $1/k$ in every limiting law at fixed $k$,
by Proposition~\ref{prop:sampledHierarchy} and Lemma~\ref{lem:sampledMoments}.\\[1mm]
\noindent\emph{The event in the loop equations.}
The cutoff $\one_{\Om_N}$ in \eqref{eqn:approximateHierarchy} concerns the graph together with its sampled energy.
In the notation of \eqref{eqn:microscopicTrace}, we take
\[
 \Omega_N=\{(H,E):|s_N(\ii)|\le M_N\},
 \qquad s_N(\ii)=\frac{m_N(E+\ii/(Na(E)))+E/2}{a(E)}.
\]
The approximation \eqref{eqn:traceApproximation} and the moment bound for $t_k(\ii)$ imply
tightness of $s_N(\ii)$. For fixed $M$, restricting to $|s_N(\ii)|\le M$
bounds every factor and derivative in the hierarchy on compact
spectral sets. This allows us to transfer the equations to $s_N$ in
expectation and then to choose one deterministic $M_N\uparrow\infty$
sufficiently slowly for every order and every compact set
(Proposition~\ref{prop:graphHierarchy}). In particular, $\PP(\Om_N^c)\to0$.

\section{A local law at height \texorpdfstring{$\sqrt d/N$}{sqrt(d)/N}}
\label{sec:initialLocalLaw}

For a real symmetric matrix $D$, write $D^{(i)}$ for its principal minor with row and column $i$ deleted,
and $\one_J(D)$ for its spectral projection on $J$.
A subscript on an expectation
specifies the variables being averaged. Throughout the proof, $J\subset(-2,2)$ is a compact interval
of positive length. When $J$ contains the support $I$ of the energy distribution, we take $I\subset\operatorname{int}J$.
Constants may depend on these intervals and on $\|f\|_\infty$.

If we delete $r={\rm O}(1)$ vertices chosen independently of the graph,
the corresponding principal minor of $H$ has the same law as
$H_n\deq A_n/\sqrt{Np(1-p)}$, where $n=N-r$ and $A_n$ is the adjacency matrix of
$\mathbb{G}(n,p)$. In particular, $H_N=H$, and the
off-diagonal entries retain variance $1/N$ for every $n$. Throughout
this section, $E$ is uniform on $J$ and $i_0$ is uniform on the $n$
vertices, independently of each other and of the graph.

\begin{proposition}\label{prop:initialLocalLaw}
For $\eta_*=\sqrt d/N$, $E$ and $i_0$ as above, we have
\begin{equation}\label{eqn:initialDiagonalLaw}
 \EE\left|\im\big[(H_n-E-\ii\eta_*)^{-1}\big]_{i_0i_0}-a(E)\right|\to0 .
\end{equation}
\end{proposition}

In the Schur complement, the imaginary part of the denominator depends
on how much of the deleted row lies in the spectral subspace near the
energy under consideration. A sparse row can have very small projection
onto this subspace if the spectral weight of this subspace is concentrated on a few
vertices. We therefore estimate the probability of a small projection
for a centered row $x=(x_j)_j$, where $x_j=(\xi_j-p)/\sqrt{Np(1-p)}$ and the $\xi_j$
are independent Bernoulli variables of parameter $p$. We will use this estimate again
in Section~\ref{sec:largeCoordinates}.

\begin{lemma}\label{lem:smallBall}
Let $B$ be a real symmetric matrix with spectrum contained in $[0,1]$. Assume that $B_{jj}\le h$ on a set $S$ of
coordinates, where $h>0$, and put $b=\sum_{j\in S}B_{jj}$. Then, there is an absolute constant $c>0$ such that,
for every fixed vector $x_0$,
\begin{equation}\label{eqn:smallBall}
 \PP\Bigl((x+x_0)^\top B(x+x_0)<cb/N\Bigr)\le\exp\{-cb\min(1,p/h)\}.
\end{equation}
If $x$ is independent of $(B,S,h)$, the bound holds conditionally on  $B,S,h$ and on the coordinates
$(x_j)_{j\notin S}$, and  $x_0$ may depend on all these variables.
\end{lemma}
\begin{proof}
After conditioning, write $N(x+x_0)^\top B(x+x_0)=\|D\zeta-v\|^2$, where the columns $D_j$ are
the nonzero columns of $B^{1/2}$ indexed by $S$, $\zeta_j=\sqrt N x_j$, and $v$ is fixed.
Write $h_j=\|D_j\|^2$, so that $\sum_j h_j=b$. For a standard Gaussian vector $g$, the covariance
of $Y=D^\top g$ satisfies
\[
 D^\top D\le I=\operatorname{diag}\big(h_j^{-1}\EE Y_j^2\big).
\]
Let $\varphi$ be the characteristic function of $\zeta_j$. Gaussian integration, followed by the Gaussian
H\"older inequality of Chen, Dafnis and Paouris \cite[Theorem~1(i)]{CheDafPao2015} with exponents $1/h_j$, gives
\[
 \EE \ee^{-t\|D\zeta-v\|^2}
 \le \EE\prod_j|\varphi(\sqrt{2t}\,Y_j)|
 \le \prod_j\left(\EE|\varphi(\sqrt{2t h_j}\,Z)|^{1/h_j}\right)^{h_j},
\]
where $Z$ is a standard real Gaussian. Take $t=\tfrac14\min(1,p/h)$. We have $th_j\le p/4$ and
\[
 |\varphi(u)|^2=1-4p(1-p)\sin^2\!\big(u/(2\sqrt{p(1-p)})\big).
\]
On $1/2\le|Z|\le1$, the integrand in each factor is at most $\ee^{-c_1t}$. It is at most one elsewhere.
Thus each expectation is at most $\ee^{-c_2t}$, and the product is at most $\ee^{-c_2tb}$. Markov's
inequality gives \eqref{eqn:smallBall}.
\end{proof}

\subsection{One step of the Schur complement.\ }\label{sec:schurStep}
Center the off-diagonal entries of $H_n$ and denote the resulting matrix by $W$. For a set $D$ of
deleted vertices, let $R_D=(W^{(D)}-z)^{-1}$, where $z=E+\ii\eta$, and write $m=\scm(z)$. Fix
\[
 0<t_0<\tfrac14\inf_{E\in J,\,0\le\eta\le1}\im\scm(E+\ii\eta).
\]
To measure how many diagonal entries are far from $m$, set
\[
 F_D(\eta)=\frac1N\sum_{j\notin D}\min\{1,|(R_D)_{jj}-m|/t_0\}.
\]
We always take $|D|={\rm O}(1)$. 

\begin{lemma}[One Schur complement step]\label{lem:oneSchurStep}
Let $\eta_*\le\eta\le\eta'\le 1$ be deterministic heights with $\eta'\le 2\eta$, and put $\kappa=\min(d,N\eta)$. For all sufficiently large $N$,
\[
 \PP\bigl(F_\varnothing(\eta')\le 1/20,\ F_\varnothing(\eta)>1/100\bigr)
 \le C\left[\frac{1}{N\eta}+
 \min\bigl\{d \ee^{-c\kappa}+p(1+\log N),\,N \ee^{-c\kappa}\bigr\}\right],
\]
where $c,C>0$ depend only on $J$ and the choice of $t_0$.
\end{lemma}
\begin{proof}[Proof of Lemma~\ref{lem:oneSchurStep}]
The Green function identity for minors and the Ward identity give
\begin{equation}\label{eqn:minorComparison}
 \sum_{j\notin D\cup\{i\}}\big|(R_D)_{jj}-(R_{D\cup\{i\}})_{jj}\big|
 \le\frac{\im(R_D)_{ii}}{\eta |(R_D)_{ii}|}\le\eta^{-1},
 \qquad\quad |F_D-F_{D\cup\{i\}}|\le\frac{C}{N\eta}.
\end{equation}
Suppose that $F_D(\eta')\le 1/20$. By spectral decomposition, for $\eta'/2\le\eta\le\eta'$ we have
\[
 \tfrac12\im (R_D(E+\ii\eta'))_{jj}
 \le \im (R_D(E+\ii\eta))_{jj}
 \le 2\im (R_D(E+\ii\eta'))_{jj}.
\]
Hence at height $\eta$ at least $0.9N$ of the diagonal imaginary parts
lie in $[c_0,C_0]$, for constants $c_0,C_0>0$ depending only on $J$.
This bound is also stable under one or two further vertex deletions.
For each resulting minor, \eqref{eqn:minorComparison} shows that at most
${\rm O}(\eta^{-1})$ of the retained entries change by more than
$c_0/2$. Since $N\eta\ge\sqrt d\to\infty$, this is ${\rm o}(N)$. Thus, for
all sufficiently large $N$, each such minor has at least $0.8N$
diagonal imaginary parts in $[c_0/2,2C_0]$ at height $\eta$. We call
a minor with this property \emph{regular at height $\eta$}.

Fix a minor regular at height $\eta$, and let $S$ be the set of vertices
$i\notin D$ for which $c_0/2\le\im (R_D)_{ii}\le 2C_0$. By regularity,
$|S|\ge 0.8N$. We apply Lemma~\ref{lem:smallBall} to $B\deq\eta\im R_D$.
This is a real symmetric matrix with spectrum in $[0,1]$, and
\[
 \max_{i\in S}B_{ii}\le 2C_0\eta,
 \qquad
 \sum_{i\in S}B_{ii}\ge \tfrac12 c_0\eta\,|S|\ge cN\eta.
\]
Thus we may take $h=2C_0\eta$ and have $b\ge cN\eta$. For an
independent centered row $x$, the lemma gives
\begin{equation}\label{eqn:quadraticLowerTail}
 \PP_x\bigl(x^\top\im R_D\,x<c_2\bigr)
 \le C \ee^{-c\min(d,N\eta)},
\end{equation}
where $\PP_x$ denotes probability over $x$ with the minor and $E$ held
fixed.

We next compare the quadratic form of each row with a common trace.
Fix $M>\max\{1/c_2,4/c_0\}$ and let $\phi$ be the nearest-point
projection onto the closed disk $\{z\in\mathbb C:|z|\le M\}$. Write
\[
 R\deq R_\varnothing,\qquad L_i\deq R_{\{i\}},\qquad
 m_c\deq \frac1N\sum_j\phi(R_{jj}),\qquad U_i\deq x_i^\top L_i x_i,
\]
where $x_i$ is the off-diagonal part of row $i$. For $s>0$, we call
a row $i$ \emph{accurate at height $\eta$} if $|R_{ii}|\le M$ and
$|U_i-m_c|\le 4s$. Let $P\deq\{F_\varnothing(\eta')\le1/20\}$. We will prove that
\begin{align}
 \PP(P,\ i\text{ inaccurate})
 &\le C_s\bigl\{d \ee^{-c_s\min(d,N\eta)}
       +(N\eta)^{-1}+p(1+\log N)\bigr\},\label{eqn:sparseRowError}\\
 \PP(P,\ i\text{ inaccurate})
 &\le C_s\bigl\{N \ee^{-c_s\min(d,N\eta)}
       +(N\eta)^{-1}\bigr\}.\label{eqn:uniformRowError}
\end{align}
On $P$ the minor with $i$ deleted is regular at
height $\eta$. Regularity is determined by this minor and $E$, so we
may condition on both and apply \eqref{eqn:quadraticLowerTail} to the independent row
$x_i$. As $M>1/c_2$, by the Schur complement formula we get
\[
 |R_{ii}|=\frac{1}{|z+U_i|}\le\frac{1}{\eta+x_i^\top\im L_i\,x_i},
 \qquad
 \PP(P,\ |R_{ii}|>M)\le C \ee^{-c\min(d,N\eta)}.
\]
To estimate $U_i-m_c$, decompose the diagonal terms in $U_i$ as
\[
 \sum_{j\ne i}x_{ij}^2(L_i)_{jj}= \frac1N\sum_{j\ne i}\phi((L_i)_{jj})+\sum_{j\ne i}(x_{ij}^2-N^{-1})\phi((L_i)_{jj})+\sum_{j\ne i}x_{ij}^2\big((L_i)_{jj}-\phi((L_i)_{jj})\big).
\]
The first sum differs from $m_c$ by at most $M/N+(N\eta)^{-1}$, by \eqref{eqn:minorComparison} and the Lipschitz bound
for $\phi$. In the second sum the centered terms, conditionally on the minor, have modulus at most $C_M/d$ and
total variance at most $C_M/d$. Bernstein's inequality for the real and imaginary parts bounds the
probability of an error larger than $s$ by $C_s \ee^{-c_s d}$. For the last sum let $B_{ij}\deq\{|(L_i)_{jj}|>M\}$. On $P$ the minor with both $i$ and $j$ deleted is
regular. This regularity condition and $B_{ij}$ are independent of the edge $A_{ij}$. Attaching row $j$ to the
twice-deleted minor and using \eqref{eqn:quadraticLowerTail}, we obtain
\begin{align*}
 \PP(P,\ \exists j:A_{ij}=1,\ B_{ij})&\le C d \ee^{-c\min(d,N\eta)},\\
 \PP(P,\ \exists j:B_{ij})&\le C N \ee^{-c\min(d,N\eta)}.
\end{align*}
It remains to control the contribution from exceptional diagonal entries
of $L_i$. If no edge from $i$ meets a vertex $j$ with an exceptional
entry, then $(x_i)_j=-p/\sqrt{Np(1-p)}$ at every such vertex. On this event the
exceptional contribution is bounded in modulus by
\[
 D_i\deq\left(\frac{p}{\sqrt{Np(1-p)}}\right)^2\sum_{j\ne i}|(L_i)_{jj}|.
\]
To estimate $D_i$, write $\lambda_\alpha^{(i)}$ for the
eigenvalues of the minor. The spectral decomposition gives $\sum_{j\ne i}|(L_i)_{jj}| \le \sum_\alpha |\lambda_\alpha^{(i)}-E-\ii\eta|^{-1}$.
Since $E$ is uniform on $J$ and independent of the minor, averaging over
$E$ bounds each term on the right-hand side by $C_J(1+\log N)$ for $\eta\ge\eta_*$.
We conclude that $\EE D_i\le Cp(1+\log N)$. For the off-diagonal contribution, write
\[
 Q_i\deq\sum_{j\ne\ell}(x_i)_j(L_i)_{j\ell}(x_i)_\ell,
\]
where both indices range over the vertices of the minor. Conditionally on
the minor and $E$, the entries of $x_i$ are independent and centered,
with variance $1/N$. Hence by symmetry of $L_i$,
\[
 \EE_{x_i}|Q_i|^2=\frac{2}{N^2}\sum_{j\ne\ell}|(L_i)_{j\ell}|^2.
\]
Averaging over $E$ and using $\int_J|\lambda-e-\ii\eta|^{-2}\,\dd e\le\pi/\eta$, we obtain
\begin{equation}\label{eqn:offDiagonalVariance}
 \EE |Q_i|^2\le\frac{2}{N^2}\EE\tr L_i^*L_i\le\frac{C}{N\eta}.
\end{equation}
Together with the preceding estimates, Markov's inequality applied to
$D_i$ and $|Q_i|^2$ gives \eqref{eqn:sparseRowError}. For \eqref{eqn:uniformRowError} we use
the event that the minor has no exceptional diagonal entries, on which
only the off-diagonal estimate \eqref{eqn:offDiagonalVariance} is needed for these
remaining terms.

We now use row accuracy to control $F_\varnothing(\eta)$. On $P$, at
least $0.9N$ rows satisfy $\im R_{ii}\ge c_0$. If at most $\epsilon N$
rows are inaccurate, with $\epsilon<1/10$, then at least
$(0.9-\epsilon)N$ satisfy this bound and are accurate. Since
$\phi(R_{ii})=R_{ii}$ on accurate rows and $\im\phi(R_{ii})\ge0$ on
all rows, we obtain $\im m_c\ge c_*\deq c_0/2$. At an accurate row, $|U_i-m_c|\le4s$. For $s<c_*/8$, the Schur complement
formula therefore gives
\[
 \left|R_{ii}+\frac{1}{z+m_c}\right|
 =\frac{|U_i-m_c|}{|z+U_i|\,|z+m_c|}\le C_Js.
\]
The comparison value $-(z+m_c)^{-1}$ has modulus at most $1/c_*<M$,
so its distance to $\phi(R_{ii})$ is at most $2M$ on the inaccurate
rows. Averaging and recalling that $n=N+{\rm O}(1)$ gives
\[
 \left|m_c+\frac{1}{z+m_c}\right|
 \le C_{J,M}(s+\epsilon+N^{-1}).
\]

The other root $m_-=-z-m$ of the semicircle equation satisfies
$\im m_-\le-c_J$ uniformly in the bulk interval $J$. Since $\im m_c>0$,
the factor $|m_c-m_-|$ is bounded below by $c_J$. Factoring
$m_c^2+zm_c+1=(m_c-m)(m_c-m_-)$ now gives
$|m_c-m|\le C_{J,M}(s+\epsilon+N^{-1})$. By the row comparison above
and $m=-(z+m)^{-1}$, the same bound holds for $|R_{ii}-m|$ at every
accurate row. Hence
\begin{equation}\label{eqn:schurStability}
 F_\varnothing(\eta)\le\epsilon+C_{J,t_0,M}(s+\epsilon+N^{-1}).
\end{equation}
Choosing $s$ and $\epsilon$ sufficiently small makes the right-hand
side less than $1/100$ for all large $N$. On $P$, the event $F_\varnothing(\eta)>1/100$ therefore requires more than $\epsilon N$ inaccurate rows. Applying Markov's inequality to their number and using \eqref{eqn:sparseRowError} and \eqref{eqn:uniformRowError} gives the stated bound.
\end{proof}

\subsection{Descent in the spectral parameter.\ }\label{sec:spectralDescent} As in the proof of the local law for Wigner matrices in \cite[Section~2]{ErdSchYau2009}, we lower the imaginary part of the spectral parameter in dyadic steps from $1$ to
$\eta_*$. When $d$ grows slowly, the sum of the one-step error bounds over
these ${\rm O}(\log N)$ heights need not vanish. We therefore compare
the first height at which the bound fails for the full matrix with the corresponding heights for its minors.

\begin{lemma}[Descent for the centered matrix]\label{lem:centeredDescent}
Let $R(z)=(W-z)^{-1}$, and let $E$ and $i_0$ be uniform on $J$ and on the $n$ vertices, respectively, independently of each other and of $W$.
At height $\eta_*=\sqrt d/N$,
\[
 R_{i_0i_0}(E+\ii\eta_*)-\scm(E+\ii\eta_*)\to 0
 \qquad\text{in probability}.
\]
\end{lemma}

\begin{proof}
We start the iteration at height $\eta=1$ by showing that
$\EE F_\varnothing(1)\to0$. Write $z=E+\ii$ and $m_0=N^{-1}\tr R(z)$.
Since $\|L_i\|\le1$, conditioning on the minor gives
\[
 \EE_{x_i}|U_i-N^{-1}\tr L_i|^2
 \le \frac{C}{Nd}\sum_{j\ne i}|(L_i)_{jj}|^2
     +\frac{2}{N^2}\tr L_i^*L_i
 \le C(d^{-1}+N^{-1}).
\]
By \eqref{eqn:minorComparison}, deleting the vertex $i$ changes the normalized trace by
at most $2/N$. Moreover, $z+U_i$ and $z+m_0$ both have imaginary part
at least one. The Schur complement formula and Cauchy--Schwarz therefore give
\[
 \EE\frac1N\sum_i\left|R_{ii}+\frac1{z+m_0}\right|
 \le C(d^{-1/2}+N^{-1/2}).
\]
Averaging over $i$ and using $n/N=1+{\rm O}(N^{-1})$, we obtain
$m_0+(z+m_0)^{-1}\to0$ in probability.
Since $m_0$ is bounded, factoring the equation
gives $m_0-\scm(z)\to0$ in probability, as in the preceding subsection.
Substituting this into the diagonal estimate yields
$F_\varnothing(1)\to0$ in probability, and boundedness of
$F_\varnothing$ gives convergence in expectation.

We first consider
$d>N^{1/4}$, where the one-step errors can be summed directly. Let
$1=\eta_0>\cdots>\eta_R=\eta_*$ be a dyadic grid, with the last step
shortened if necessary. If the threshold $1/20$ is first exceeded at
$\eta_r$ for some $r\ge1$, then $F_\varnothing(\eta_{r-1})\le1/20$.
By \eqref{eqn:schurStability}, more than $\epsilon N$ rows must therefore be
inaccurate at $\eta_r$. Applying Markov's inequality to the number of inaccurate rows and
summing \eqref{eqn:uniformRowError} over the grid, we obtain
\[
 \PP\left(\max_{0\le r\le R}F_\varnothing(\eta_r)>1/20\right)
 \le {\rm o}(1)+C_s\bigl[N(1+\log N)\ee^{-c_sN^{1/8}}
                    +(N\eta_*)^{-1}\bigr]={\rm o}(1).
\]
The first ${\rm o}(1)$ accounts for failure at height $1$. For the
exponential term we used $\min(d,N\eta_r)\ge\sqrt d>N^{1/8}$.
For the remaining term we use, here and below, the geometric bound
$\sum_r(N\eta_r)^{-1}\le C/(N\eta_R)$.

For $d\le N^{1/4}$, we first descend to $h=d^3/N$. We use a common
random threshold so that deleting a vertex is unlikely to change the
height at which the threshold is first crossed. Take a dyadic grid
$1=\eta_0>\cdots>\eta_L=h$, and choose $\Theta$ uniformly on
$[1/40,1/20]$, independently of $W$ and $E$. For each minor $D$, let
$\tau_D$ be the first index $r$ such that $F_D(\eta_r)>\Theta$, with
$\tau_D=\infty$ if there is no such index. Conditionally on $W,E$, two
nested minors can have different stopping indices only if, at some
height $\eta_r$, the common threshold lies between their values of $F$.
By \eqref{eqn:minorComparison}, this interval has length at most $C/(N\eta_r)$.
Summing over the grid gives
\begin{equation}\label{eqn:stoppingComparison}
 \PP_\Theta(\tau_D\ne\tau_{D\cup\{i\}})
 \le C\sum_{r=0}^L (N\eta_r)^{-1}
 \le \frac{C}{Nh}=Cd^{-3}.
\end{equation}

Write $\tau=\tau_\varnothing$, $\tau_i=\tau_{\{i\}}$, and
$\tau_{ij}=\tau_{\{i,j\}}$. We call a stopping index \emph{active} if
it belongs to $\{1,\ldots,L\}$. At an active index, the preceding value
of $F$ is at most $\Theta\le1/20$, so the corresponding minor is
regular at the stopping height. To estimate $R_{ii}$ at height $\eta_\tau$ when $\tau$ is active, we
replace $\tau$ by $\tau_i$. By \eqref{eqn:stoppingComparison}, the two indices agree
except on an event of probability ${\rm O}(d^{-3})$. The advantage is that,
conditionally on $E,\Theta$ and the minor with $i$ deleted, $\tau_i$ is
fixed and $x_i$ retains its original law. When $\tau_i$ is active, we
may therefore apply \eqref{eqn:quadraticLowerTail} at height $\eta_{\tau_i}$. Since
$N\eta_{\tau_i}\ge Nh=d^3$, we obtain
\[
 \PP\bigl(\tau\text{ active},\ |R_{ii}(E+\ii\eta_\tau)|>M\bigr)
 \le C\bigl(\ee^{-cd}+d^{-3}\bigr).
\]
The same replacement fixes the coefficients $\phi((L_i)_{jj})$ before
averaging over $x_i$. Bernstein's inequality, applied conditionally, then bounds
the probability that $\tau$ is active and the corresponding centered
sum exceeds $s$ in modulus by $C_s(\ee^{-c_s d}+d^{-3})$.

It now remains to bound the probability that an edge from the vertex $i$ meets an
exceptional diagonal entry at the stopping height. Write
$B_{ij}(r)\deq\{|(L_i(\eta_r))_{jj}|>M\}$. For each $j\ne i$, we first delete $i$ to separate the edge $A_{ij}$
from the stopping rule, and then delete $j$ so that we can apply the
row estimate \eqref{eqn:quadraticLowerTail} at the selected height. First,
replacing $\tau$ by $\tau_i$ costs ${\rm O}(d^{-3})$ by \eqref{eqn:stoppingComparison}.
Both $\tau_i$ and $B_{ij}(\tau_i)$ are then determined by $E,\Theta$
and the minor with $i$ deleted, independently of $A_{ij}$. Hence,
\[
\PP\bigl(\tau\text{ active},\
       \exists j\ne i:\ A_{ij}=1,\ B_{ij}(\tau)\bigr)\le Cd^{-3}
       +p\sum_{j\ne i}\PP\bigl(\tau_i\text{ active},B_{ij}(\tau_i)\bigr)
 \le Cd^{-3}+Cd(d^{-3}+\ee^{-cd})={\rm o}(1).
 \]
For the second inequality, we replace $\tau_i$ by $\tau_{ij}$ in each
summand. Conditionally on $E,\Theta$ and the twice-deleted minor, we may
now apply \eqref{eqn:quadraticLowerTail} to row $j$ at the selected height. The order of
the deletions matters here. Each second replacement costs ${\rm O}(d^{-3})$,
but the factor $p$ is already present, so their total cost is ${\rm O}(d^{-2})$.
For $D_i$ and $Q_i$ we can sum the estimates directly over the grid:
\[
 \sum_r\EE D_i(\eta_r)\le Cp(1+\log N)^2={\rm o}(1),\qquad\quad
 \sum_r\EE|Q_i(\eta_r)|^2\le \frac{C}{Nh}=Cd^{-3}.
\]
If $\tau$ is active, then $F_\varnothing(\eta_\tau)>\Theta\ge 1/40$.
Hence by \eqref{eqn:schurStability} and the above estimates we have
\[
 \PP(\tau\text{ active})\le\frac{1}{\epsilon N}\sum_i
 \PP\bigl(\tau\text{ active},\ i\text{ inaccurate at }\eta_\tau\bigr)={\rm o}(1).
\]
Since $\PP(\tau=0)={\rm o}(1)$ by the estimate at height $1$, we conclude that
$F_\varnothing(h)\le1/20$ with probability tending to one.

From $h$ to $\eta_*$ there are only ${\rm O}(1+\log d)$ dyadic steps, since
$h/\eta_*=d^{5/2}$. We return to the fixed threshold $1/20$ and use
\eqref{eqn:sparseRowError} and \eqref{eqn:schurStability} to bound the probability of a first
crossing by
\[
 {\rm o}(1)+C_s\bigl[(1+\log d)d \ee^{-c_s\sqrt d}
       +(N\eta_*)^{-1}+p(1+\log N)^2\bigr]={\rm o}(1).
\]
In both degree ranges, the bound at the height preceding $\eta_*$
therefore holds with probability tending to one. At the last step,
$s$ and $\epsilon$ may be chosen arbitrarily small. The probability
bounds for inaccurate rows and the comparison with $\scm$ on accurate
rows in \eqref{eqn:sparseRowError}--\eqref{eqn:schurStability} then give
\[
 R_{i_0i_0}(E+\ii\eta_*)-\scm(E+\ii\eta_*)\to0
 \qquad\text{in probability}. \qedhere
\]
\end{proof}

\begin{proof}[Proof of Proposition~\ref{prop:initialLocalLaw}]
Write $u=p/\sqrt{Np(1-p)}$, so that $H_n=W+u\one\one^\top-uI_n$, where $\one$ is the vector of
ones. Since $u={\rm o}(1)$, shifting a uniform energy on $J$ by $u$ changes its law by ${\rm o}(1)$ in total variation.
The rank-one perturbation changes the Green function by a matrix of rank at most one and norm at
most $2/\eta_*$. Its trace norm is therefore at most $2/\eta_*$, so the mean absolute change of a diagonal
entry is at most $2/(n\eta_*)={\rm o}(1)$. We thus conclude
\[
 g_{i_0}(E)-a(E)\to 0\text{ in probability},\qquad\quad
 g_{i_0}(E)=\im\big[(H_n-E-\ii\eta_*)^{-1}\big]_{i_0i_0}.
\]
For each realization of the matrix and each vertex, $\int_\RR g_{i_0}(E)\,\dd E=\pi=\int_\RR a(E)\,\dd E$.
On each compact bulk interval, the bounded quantity $\min(g_{i_0}(E),a(E))$ tends to $a(E)$ in mean.
Exhausting $(-2,2)$ by such intervals and using $0\le\min(g_{i_0},a)\le a$, we obtain
\[
 \EE\int_\RR|g_{i_0}(E)-a(E)|\,\dd E
 =2\pi-2\EE\int_\RR\min(g_{i_0}(E),a(E))\,\dd E\to0,
\]
which implies \eqref{eqn:initialDiagonalLaw}.
\end{proof}

\section{Large coordinates of bulk eigenvectors}
\label{sec:largeCoordinates}

Let $\{u_\nu\}_{\nu=1}^n$ be a real orthonormal
eigenbasis of $H_n$ with corresponding eigenvalues $\lambda_\nu$ (see the beginning of Section~\ref{sec:initialLocalLaw} for the definition of $H_n$).
Recall from \eqref{eqn:largeCoordinateMass} that
$h_\nu(T)$ is the mass of $u_\nu$ carried by coordinates larger (in absolute value) than $\sqrt{T/N}$, for a fixed $T>0$. For a compact interval $J\subset(-2,2)$,
we will also consider an averaged version of $h_\nu(T)$ over bulk eigenvalues:
\begin{equation}\label{eqn:bulkMass}
 F_{N,J}(T)\deq\frac1N\EE\sum_{\lambda_\nu\in J}h_\nu(T),\qquad\quad
 h_\nu(T)\deq\sum_{i=1}^n |u_\nu(i)|^2\one_{\{N|u_\nu(i)|^2>T\}}.
\end{equation}

The main result of this section is the following averaged delocalization estimate for bulk eigenvectors:
\begin{proposition}[Averaged eigenvector mass]\label{prop:eigenvectorMass}
For every compact interval $J\subset(-2,2)$ and for $n=N+{\rm O}(1)$, we have
\begin{equation}\label{eqn:massTail}
 \lim_{T\to\infty}\limsup_{N\to\infty}F_{N,J}(T)=0.
\end{equation}
\end{proposition}

The proof of this proposition is divided into two parts. We first show that $F_{N,J}(d^{3/4})={\rm o}(1)$; see \eqref{eqn:intermest} below. We then lower the $T$-cutoff in dyadic steps to prove that, for any $T_0\le T\le d^{3/4}$ and some fixed $T_0>0$, we have
\[
 F_{N,J}(T)\le F_{N,J}(d^{3/4})+C_J T^{-1/12}.
\]

Choose a compact bulk interval $J'$ containing $J$ in its interior,
and write $g_i(E)=\im[(H_n-E-\ii\eta_*)^{-1}]_{ii}$, where we recall that $\eta_*=\sqrt{d}/N$.  By spectral decomposition, the contribution of $(\lambda_\nu, u_\nu)$ to $g_i(E)$ is
\begin{equation}
\label{eqn:kernpos}
 \frac{\eta_* |u_\nu(i)|^2}{(E-\lambda_\nu)^2+\eta_*^2}.
\end{equation}
If $N|u_\nu(i)|^2>d^{3/4}$, then \eqref{eqn:kernpos} is bigger than $d^{1/4}/2$ for
$|E-\lambda_\nu|\le\eta_*$, and its integral over the interval $|E-\lambda_\nu|\le\eta_*$ is
$\pi |u_\nu(i)|^2/2$. For $\lambda_\nu\in J$, the interval $|E-\lambda_\nu|\le\eta_*$ lies in $J'$
for $N$ sufficiently large. These contributions are nonnegative and, summed over $\nu$, give $g_i(E)$. Hence,
\begin{equation}
\label{eqn:intermest}
 F_{N,J}(d^{3/4})
 \le\frac{2}{\pi N}\EE\sum_i\int_{J'}
 g_i(E)\one_{\{g_i(E)>d^{1/4}/2\}}\,\dd E={\rm o}(1).
\end{equation}
To prove the second relation in \eqref{eqn:intermest} we used that on $J'$ we have
$g_i(E)\one_{\{g_i(E)>d^{1/4}/2\}}\le 2|g_i(E)-a(E)|$ for all large $N$ (with $a$ defined in \eqref{eqn:localProcess}), and then applied Proposition~\ref{prop:initialLocalLaw}. Then, to extend \eqref{eqn:intermest} to $T_0\le T\le d^{3/4}$, we estimate the mass
added when $T$ is lowered to $T/2$, namely the mass of coordinates with
$T/2<N|u_\nu(i)|^2\le T$. To do so, we relate the mass $|u_\nu(i)|^2$ at each vertex $i$ to the eigenvectors of the graph obtained by removing that vertex.
A similar approach was used by Tran, Vu and Wang to bound individual coordinates of Erd\H{o}s--R\'enyi eigenvectors in \cite[Section~3.3]{TraVuWan2013}. This will be the content of the following lemma, whose proof is presented after concluding the proof of Proposition~\ref{prop:eigenvectorMass}.
\begin{lemma}\label{lem:dyadicMass}
For $T_0\le T\le d^{3/4}$, we have
\begin{equation}\label{eqn:dyadicMass}
 F_{N,J}(T/2)-F_{N,J}(T)\le C_J T^{-1/12}.
\end{equation}
\end{lemma}

\begin{proof}[Proof of Proposition~\ref{prop:eigenvectorMass}]
Choose $j$ so that $T\le d^{3/4}/2^j<2T$. Monotonicity and \eqref{eqn:dyadicMass} give
\[
 F_{N,J}(T)-F_{N,J}(d^{3/4})\le C_J\sum_{\ell=0}^j(d^{3/4}/2^\ell)^{-1/12}\le C'_J T^{-1/12}.
\]
Together with $F_{N,J}(d^{3/4})={\rm o}(1)$ from \eqref{eqn:intermest}, this implies \eqref{eqn:massTail}, concluding the proof.
\end{proof}

\begin{proof}[Proof of Lemma~\ref{lem:dyadicMass}]
Throughout this proof we use the shorthand notations $\delta\deq T^{-1/12}$, $r\deq \delta^{-3}=T^{1/4}$. We partition the interval $J$ into
$\lceil N|J|/r\rceil$ sub-intervals $J_a$ of equal length $y$. In particular, for $N$ sufficiently large we have
$r/(2N)\le y\le r/N$. Let $E_a$ be the midpoint of $J_a$ and set
\[
 P_a\deq\one_{J_a}(H_n),\qquad k_a\deq\tr P_a,\qquad
 B_a\deq y\im(H_n-E_a-\ii y)^{-1}.
\]
Here $k_a$ counts the eigenvalues in $J_a$, and $B_a$ is a smoothed
version of $P_a$ on a scale $y$.
Notice that $0\le B_a\le I_n$ and
$B_a\ge(4/5)P_a$. Since consecutive midpoints are $y$ apart, $\sup_\lambda \sum_a \frac{y^2}{(\lambda - E_a)^2 + y^2} \leq C$, and hence
$\sum_a\tr B_a\le Cn$.

For each $J_a$, write
\[
 L_{ai}\deq\sum_{\lambda_\nu\in J_a}|u_\nu(i)|^2\one_{\{N|u_\nu(i)|^2\le T\}},
 \qquad\quad L_a\deq\sum_i L_{ai}.
\]
Thus an estimate on $L_a$ gives an upper bound on the mass in the dyadic range $T/2<N|u_\nu(i)|^2\le T$ for eigenvectors with corresponding eigenvalues in $J_a$. We will now show that to estimate the eigenvectors' mass through $L_a$
it suffices to consider the contribution only from a subset of the intervals $J_a$, since the others contribute only a negligible
${\rm O}_J(\delta)$ to the averaged mass (see \eqref{eqn:prelmbound} below). The contribution of each $J_a$ to \eqref{eqn:dyadicMass} is at most $L_a/N$,
since $L_a$ includes all coordinates with $N|u_\nu(i)|^2\le T$, in
particular those with $T/2<N|u_\nu(i)|^2\le T$. Moreover, $L_a\le k_a$,
since each of the $k_a$ eigenvectors in $J_a$ has total squared mass one. In the following we discard an interval $J_a$ if at least one of the following inequalities holds:
\[
 k_a<\delta r,\qquad \tr B_a>k_a/\delta,\qquad L_a<\delta k_a.
\]
In the first case, the interval contains so few eigenvalues that
$L_a\le k_a<\delta r$. In the second, $L_a\le k_a<\delta\tr B_a$.
In the third, we already have $L_a<\delta k_a$.  The total contribution of the discarded intervals to \eqref{eqn:dyadicMass} is therefore at most
\begin{equation}\label{eqn:prelmbound}
 \frac{\delta}{N}
 \left(\sum_a r+\sum_a\tr B_a+\sum_a k_a\right)
 ={\rm O}_J(\delta).
\end{equation}
Indeed, each interval has length at least $r/(2N)$, so
$\sum_a r\le 2N|J|$, the smoothed projections satisfy
$\sum_a\tr B_a\le Cn$, and $\sum_a k_a\le n$ since the intervals are
disjoint.

Fix a retained interval $J_a$, and write $k=k_a$, $b_j=(B_a)_{jj}$, and
set $h\deq 16Tk/(N\delta^2)$. We first show that vertices with $b_j\le h/4$
carry mass of order at least $\delta k$ (see \eqref{eqn:masssites} below). Since $\sum_j b_j\le k/\delta$,
at most $4k/(\delta h)$ vertices have $b_j>h/4$. Each contributes at
most $kT/N$ to $L_a$, hence
\[
 \sum_{b_j>h/4}L_{aj}
 \le \frac{4k}{\delta h}\frac{kT}{N}=\frac{\delta k}{4}.
\]
As $L_a\ge\delta k$ and $b_j\ge(4/5)L_{aj}$, it follows that
\begin{equation}
\label{eqn:masssites}
 \sum_{b_j\le h/4}b_j
 \ge\frac45\left(L_a-\frac{\delta k}{4}\right)
 \ge\frac35\delta k.
\end{equation}

To bound the mass $(P_a)_{ii}$ at the vertex $i$, we use the Schur
complement, which relates the diagonal Green function at $i$ to the
graph with $i$ removed and the edges joining $i$ to it. These edges
are independent of the remaining graph. To apply the preceding mass
estimate after conditioning on that graph, we first show that the
estimate survives the deletion of the vertex $i$.
Set
\[
 m\deq\tr\one_{J_a}(H_n^{(i)}),\qquad
 B'_a\deq y\im(H_n^{(i)}-E_a-\ii y)^{-1},\qquad b'_j\deq (B'_a)_{jj}.
\]
For the minor, we choose the new cutoff $h_i\deq 32Tm/(N\delta^2)$. Since
$h=16Tk/(N\delta^2)$, this gives $h_i=(2m/k)h$. By interlacing,
$m\ge k-1\ge k/2$, so the new cutoff is at least as large as $h$. Additionally, for each $j\ne i$ with
$b_j\le h/4$, we have $b'_j\one_{\{b'_j\le h_i\}}\ge b_j-|b'_j-b_j|$. Summing over these vertices we thus obtain
\[
 \sum_{\substack{j\ne i\\ b'_j\le h_i}} b'_j
 \ge \sum_{b_j\le h/4}b_j-b_i-\sum_{j\ne i}|b'_j-b_j|
 \ge \frac35\delta k-2,
\]
where in the last step we used \eqref{eqn:masssites}, $b_i\le1$, and
\eqref{eqn:minorComparison}. The mass below the new cutoff is
therefore at least $3\delta k/5-2$. This shows that the analog of \eqref{eqn:masssites} holds after removing the vertex $i$. Since
$\delta k\ge\delta^2r=T^{1/12}$ and $|m-k|\le1$, choosing $T_0$
sufficiently large gives
\begin{equation}\label{eqn:minorMass}
 m\ge\delta r-1,\qquad\quad
 \sum_{j:\,b'_j\le h_i}b'_j\ge c_1\delta m.
\end{equation}
For fixed $J_a$, both bounds in \eqref{eqn:minorMass} depend only on
the minor. We may therefore condition on the minor and, whenever these
bounds hold, apply Lemma~\ref{lem:smallBall} to the independent row $x_i$
to bound the probability that $x_i^\top B'_a x_i$ is small. This controls the mass added in the dyadic step, since the Schur complement forces this quadratic form to be small whenever $N|u_\nu(i)|^2>T/2$ for some $\lambda_\nu\in J_a$.

Fix a vertex $i$ and an interval $J_a$, and let $x_i$ be the vector of
edge weights joining $i$ to the remaining vertices. We now want to estimate the
probability of the event
\[
 A_{ia}\deq\bigl\{\eqref{eqn:minorMass}\text{ holds and }
                  x_i^\top B'_a x_i<c_2\delta m/N\bigr\}.
\]
Conditioning on $H_n^{(i)}$, we apply Lemma~\ref{lem:smallBall} to the
independent row $x_i$, using the vertices with $b'_j\le h_i$. Since the
row is uncentered, we take its mean $\frac{p}{\sqrt{Np(1-p)}}\one$ as the shift $x_0$ in Lemma~\ref{lem:smallBall}.
As $d\ge T^{4/3}$, the exponent in
the right-hand side of \eqref{eqn:smallBall} satisfies
\[
 \delta m\min(1,p/h_i)
 \ge c\min(\delta^2r,d\delta^3/T)\ge cT^{1/12}.
\]
Thus, for $c_2$ sufficiently small and $\Delta=C\exp(-cT^{1/12})$, we obtain
\begin{equation}
\label{eqn:condbound}
\PP(A_{ia}\mid H_n^{(i)})
\le\Delta\,\one_{\{m\ge\delta r-1\}}.
\end{equation}
Denote by $m_a$ the number of eigenvalues in $J_a$ after the
vertex $i$ is deleted. By interlacing, $k_a\le m_a+1$.
Since $m_a$ is determined by the minor, we can apply
\eqref{eqn:condbound} to obtain
\begin{equation}\label{eqn:exceptionalIntervals}
 \sum_a\EE[k_a\one_{A_{ia}}]
 \le \EE\sum_a(m_a+1)\PP(A_{ia}\mid H_n^{(i)})
 \le 2\Delta\,\EE\sum_a m_a
 \le CN\Delta,
\end{equation}
where we used $\delta r-1\ge1$ and $\sum_a m_a\le n$.

To use \eqref{eqn:exceptionalIntervals}, we show that a retained interval
$J_a$ can contribute to the dyadic mass at vertex $i$ only on $A_{ia}$.
Indeed, \eqref{eqn:minorMass} holds on every retained interval, so outside
$A_{ia}$ we have $x_i^\top B'_a x_i\ge c_2\delta m/N$. At $E_a+\ii y$,
the imaginary part of the Schur denominator has absolute value
$y+y^{-1}x_i^\top B'_a x_i$. Thus $P_a\le(5/4)B_a$ gives
\[
 \sum_{\lambda_\nu\in J_a}|u_\nu(i)|^2=(P_a)_{ii}
 \le \frac{5y^2}{4(y^2+x_i^\top B'_a x_i)}
 \le \frac{Cr}{N\delta^2}
 =\frac{CT^{5/12}}{N}\le\frac{T}{2N},
\]
where we used $y\le r/N$, $m\ge\delta r-1$, and $T\ge T_0$, with $T_0$
sufficiently large. Thus $N|u_\nu(i)|^2\le T/2$ for every $\nu$ with $\lambda_\nu\in J_a$, so lowering the threshold from $T$ to $T/2$ adds no mass at vertex $i$ from this interval. On $A_{ia}$, each coordinate counted in \eqref{eqn:dyadicMass} has
squared magnitude at most $T/N$, and there are at most $k_a$ such
coordinates at $i$. The normalized contribution of all retained
intervals is therefore at most
\[
 \frac{T}{N^2}\sum_i\sum_a\EE[k_a\one_{A_{ia}}]\le CT\Delta
\]
by \eqref{eqn:exceptionalIntervals}. Adding the contribution of the
discarded intervals gives a bound $C_J\delta+CT\Delta\le C'_J T^{-1/12}$. This proves \eqref{eqn:dyadicMass}, concluding the proof.
\end{proof}

\section{Sampling the diagonal Green function}\label{sec:sampledDiagonal}

The goal of this section is to prove Theorem~\ref{thm:averagedLaw}.
We first use Proposition~\ref{prop:eigenvectorMass} to compare a
randomly weighted sum of diagonal Green function entries with the
normalized trace (see Lemma~\ref{lem:sampledTrace} below). This comparison enters the proof of the local law in Section~\ref{sec:LLproof}
in two places: In the Schur denominator at a vertex $i$, the weights
are the squares of the centered entries of the incident column. The
comparison allows us to replace the diagonal part of the quadratic
form by the trace of the minor. We then average the resulting Schur
equation over $k$ uniformly sampled vertices. Applying the comparison
to this sample allows us to replace the average of $G_{ii}$ by $m_N$
and hence obtain the semicircle equation for $m_N$.
We recall that throughout the proof, $E$ is independent of the graph and has bounded density
$f$ supported on a compact subset $I\subset(-2,2)$.

\subsection{Preliminaries: Sampling the diagonal.\ }
We exploit that averaging over $E$ allows us to estimate a sum of Green function poles by
the total variation of its spectral measure. We record the following estimate, which is 
also used for the truncated kernel in Section~\ref{sec:sampledBlock}.

\begin{lemma}[Weak bound for the Cauchy transform]\label{lem:weakCauchy}
Let $\mu$ be an $\mathbb{R}^n$-valued measure on $\RR$ of finite total
variation. For $K(t)=(t-\ii\eta)^{-1}$ with $\eta>0$, or
$K(t)=\one_{\{|t|>y\}}/t$ with $y>0$, we have, for every $b>0$,
\begin{equation}\label{eqn:weakCauchy}
 \left|\left\{e\in\RR:
 \left\|\int_\RR K(x-e)\,\dd\mu(x)\right\|>b\right\}\right|
 \le \frac{C}{b}\|\mu\|_{\TV}.
\end{equation}
Here $|\cdot|$ denotes Lebesgue measure and $\Vert \cdot \Vert$ the Euclidean norm on $\mathbb{C}^n$, and $C$ is independent
of $n$, $\eta$, and~$y$. 

If $\mu$ has finite support, the
estimate also holds for $K(t)=1/t$. 
\end{lemma}

\begin{proof} We start by considering the case $K(t)=(t-\ii\eta)^{-1}$. 
First note that the Poisson kernel $\im K(t) = \eta/(t^2+\eta^2)$ has integral $\pi$. Its
convolution with $\mu$ therefore has $L^1$ norm at most
$\pi\|\mu\|_{\TV}$. The conjugate Poisson integral with kernel $\re K(t) = t/(t^2 + \eta^2)$ is its Hilbert
transform up to sign. Applying the Hilbert-space-valued weak $(1,1)$
estimate \cite[Proposition~C.2]{AizElgNabSchSto2006} to this convolution
thus gives \eqref{eqn:weakCauchy} for the whole Cauchy kernel $K(t)=(t-\ii\eta)^{-1}$. Note that the constant is
uniform in the dimension since all the Euclidean spaces embed
isometrically into the Hilbert space $\ell^2$.

Next, for the truncated kernel, $K(t)=\one_{\{|t|>y\}}/t$, we use
\[
 \left|\frac{\one_{\{|t|>y\}}}{t}-\frac{t}{t^2+y^2}\right|
 \le \frac{y}{t^2+y^2}.
\]
Therefore, replacing $\frac{t}{t^2 + y^2}$ with the truncated kernel introduces an error of $L^1$ norm at most $\pi\|\mu\|_{\TV}$ and the claim thus follows from the discussion above.

Finally, for a measure with finite support, its Cauchy transform converges for
Lebesgue-almost every $e$ as $\eta\downarrow0$. Fatou's lemma
therefore gives \eqref{eqn:weakCauchy} also at $\eta=0$.
\end{proof}

Let $H_n$ be a principal minor obtained by deleting a fixed number of
vertices, possibly none, as in Section~\ref{sec:initialLocalLaw}.
Write $(\lambda_\nu,u_\nu)_{\nu=1}^n$ for its eigenpairs and recall
$h_\nu(T)$ and $F_{N,J}(T)$ from \eqref{eqn:bulkMass}.

\begin{lemma}[Weighted diagonal estimate]\label{lem:weightedDiagonal}
Let $Z_1,\ldots,Z_n$ be nonnegative random weights, jointly independent
of $(H_n,E)$. Suppose that, for some $s>0$,
\[
 \EE Z_i=\frac1N,\qquad
 \operatorname{Var}(Z_i)\le\frac{C}{Ns},\qquad
 \operatorname{Cov}(Z_i,Z_j)\le0\quad(i\ne j).
\]
Fix a compact interval $J\subset(-2,2)$ with $I\subset\operatorname{int}J$,
and set $c_\nu\deq\sum_{i=1}^n(Z_i-N^{-1})|u_\nu(i)|^2$.
Then, conditionally on $H_n$, for each $T>0$ we have
\begin{equation}\label{eqn:sampledWeight}
 \EE_Z|c_\nu|\le \frac1N\left(C\sqrt{T/s}+2h_\nu(T)\right).
\end{equation}

Consequently, for every $b>0$ and either kernel of
Lemma~\ref{lem:weakCauchy}, with deterministic $\eta\ge0$ or $y>0$,
we have
\begin{equation}\label{eqn:sampledDiagonalError}
 \PP\left(\left|\sum_{\nu=1}^n c_\nu K(\lambda_\nu-E)\right|>b\right)
 \le C_b\left(\sqrt{T/s}+F_{N,J}(T)+s^{-1}\right).
\end{equation}
\end{lemma}

\begin{proof}
Condition on $H_n$ and fix $\nu$. Split the sum defining $c_\nu$
according to whether $N|u_\nu(i)|^2\le T$ or $N|u_\nu(i)|^2>T$.
Since the weights $|u_\nu(i)|^2$ are nonnegative and distinct $Z_i$
have nonpositive covariance, the variance of the first sum satisfies
\[
 \operatorname{Var}_Z\left(
 \sum_{N|u_\nu(i)|^2\le T}(Z_i-N^{-1})|u_\nu(i)|^2\right)
 \le \frac{C}{Ns}\sum_{N|u_\nu(i)|^2\le T}|u_\nu(i)|^4
 \le \frac{CT}{N^2s}.
\]
In the last step we used $|u_\nu(i)|^2\le T/N$ on the summation set
and $\sum_i|u_\nu(i)|^2=1$. For the second sum, the bound
$\EE|Z_i-N^{-1}|\le 2/N$ gives an expected absolute value of at most
$2h_\nu(T)/N$. Taking the square root of the variance bound for the
first sum yields \eqref{eqn:sampledWeight}.

We now prove \eqref{eqn:sampledDiagonalError}. First, for the eigenvalues in $J$, condition on $H_n$ and the $c_\nu$ weights.
The measure $\sum_{\lambda_\nu\in J}c_\nu\delta_{\lambda_\nu}$ is now
fixed. Applying \eqref{eqn:weakCauchy} and using the density bound for
$E$, we find
\begin{equation} \label{eq:Jcontribution}
    \PP_E\left(\left|\sum_{\lambda_\nu\in J}
 c_\nu K(\lambda_\nu-E)\right|>b/2\right)
 \le \frac{C\|f\|_\infty}{b}\sum_{\lambda_\nu\in J}|c_\nu|. 
\end{equation}
Taking expectation and using \eqref{eqn:sampledWeight} gives the first
two terms on the right-hand side of \eqref{eqn:sampledDiagonalError}.

Second, for the eigenvalues outside $J$, condition instead on $H_n$ and $E$.
Their contribution is $\sum_i(Z_i-N^{-1})D_i$, where
\[
 D_i=\sum_{\lambda_\nu\notin J}K(\lambda_\nu-E)|u_\nu(i)|^2,
 \qquad |D_i|\le\operatorname{dist}(I,J^c)^{-1}.
\]
The last bound follows from $\sum_\nu|u_\nu(i)|^2=1$. Split the real
and imaginary parts of $D_i$ into positive and negative parts.
For each resulting set of nonnegative coefficients, say, $a_i$, we have
\[
 \operatorname{Var}_Z\left(\sum_i(Z_i-N^{-1}) \, a_i\right)
 \le\frac{C}{Ns}\sum_i a_i^2\le\frac{C_{I,J}}s.
\]
To conclude, Chebyshev's inequality and a union bound give a probability at most
$C_b/s$ for the contribution from outside $J$ to exceed $b/2$ in
absolute value. Combining this with the estimate obtained below \eqref{eq:Jcontribution}, we obtain \eqref{eqn:sampledDiagonalError}.
\end{proof}

Armed with Lemma~\ref{lem:weightedDiagonal}, we can now show that the trace of the Green function can be effectively sampled. 

\begin{lemma}[Sampling the trace]\label{lem:sampledTrace}
Let $j_1,\ldots,j_k$ be sampled uniformly without replacement from
the $N$ vertices, independently of $(H,E)$. For every deterministic
sequence $\eta_N\ge0$ and every $b>0$,
\[
 \lim_{k\to\infty}\limsup_{N\to\infty}
 \PP\left(\left|\frac1k\sum_{\ell=1}^k
 G_{j_\ell j_\ell}(E+\ii\eta_N)-m_N(E+\ii\eta_N)
 \right|>b\right)=0 .
\]
\end{lemma}

\begin{proof}
Set $S\deq\{j_1,\ldots,j_k\}$ and $Z_i\deq k^{-1}\one_{\{i\in S\}}$.
The inclusion indicators form a uniform permutation of $k$ ones and
$N-k$ zeros. They are negatively associated by
\cite[Theorem~2.11]{JoaPro1983}, so distinct weights have nonpositive
covariance. Moreover, $\EE Z_i=1/N$ and $\EE Z_i^2=1/(Nk)$.
By spectral decomposition, we have that
\begin{equation*}
    \frac1k\sum_{\ell=1}^k
 G_{j_\ell j_\ell}(E+\ii\eta_N)-m_N(E+\ii\eta_N) = \sum_\nu \frac{c_\nu}{\lambda_\nu-E-\ii\eta_N} \,. 
\end{equation*}
 We may therefore
apply Lemma~\ref{lem:weightedDiagonal} with $n=N$ and $s=k$.
At fixed $T$, take first $N\to\infty$ and then $k\to\infty$.
The remaining bound tends to zero as $T\to\infty$ by
Proposition~\ref{prop:eigenvectorMass}.
\end{proof}

\subsection{The averaged local semicircle law: Proof of Theorem~\ref{thm:averagedLaw}.\ } \label{sec:LLproof}
We now prove Theorem~\ref{thm:averagedLaw}. The Schur complement
formula and Lemma~\ref{lem:weightedDiagonal} yield the relation
$(z+m_N)G_{ii}+1={\rm o}_{\PP}(1)$ at a typical vertex $i$. To deduce the
semicircle equation for $m_N$, we would like to average this relation
over $i$. Since the error is controlled only in probability, we first
average over a fixed number of sampled vertices and then use
Lemma~\ref{lem:sampledTrace} to recover $m_N$ from their diagonal
entries, yielding \eqref{eqn:averagedLaw}. Finally, we use
that $\im G_{jj}(E+\ii\eta)$ and $a(E)$ have the same integral
over $E \in \RR$ to deduce \eqref{eqn:integratedDiagonalLaw}.

\begin{proof}[Proof of Theorem~\ref{thm:averagedLaw}]
Throughout the proof, we write $z=E+\ii\eta$, where $\eta=\eta_N\to0$ and $N\eta\to\infty$. The argument is divided into three steps.
\\[2mm]
\noindent\emph{Step 1. The quadratic form in the Schur complement.}
Fix a vertex $i$, let $L=(H^{(i)}-z)^{-1}$, and write the off-diagonal
part of column $i$ as $x+b_0$, where $b_0=\frac{p}{\sqrt{Np(1-p)}}\one$ and $x$ is centered. By the Schur complement formula, \[-\frac{1}{G_{ii}(z)}
=z+(x+b_0)^\top L(x+b_0),\] so our goal in this first step is to show that the quadratic
form on the right-hand side equals $m_N(z)+{\rm o}_{\PP}(1)$. We first compare
$x^\top Lx$ with its conditional mean $N^{-1}\tr L$ and then estimate
the terms containing $b_0$.

Conditionally on $H^{(i)}$ and $E$, the entries of $x$ are independent
and centered, with variance $1/N$. Hence
$\EE_x[x^\top Lx]=N^{-1}\tr L$, and the fluctuation about this mean
decomposes as
\[
 x^\top Lx-\frac1N\tr L
 =\sum_j(x_j^2-N^{-1})L_{jj}
  +\sum_{j\ne\ell}x_jL_{j\ell}x_\ell .
\]
For the diagonal sum, we apply Lemma~\ref{lem:weightedDiagonal} to the
minor $H^{(i)}$ with weights $Z_j=x_j^2$. These weights are
independent of the minor and of each other, and $\EE Z_j=1/N$.
Moreover, $|x_j|\le C/\sqrt d$ gives
$\operatorname{Var}(Z_j)\le\EE x_j^4\le (C/d)\EE x_j^2=C/(Nd)$,
so we may take $s=d$. With $K(t)=(t-\ii\eta)^{-1}$, the
spectral decomposition of $L_{jj}$ gives, for every $b,T>0$,
\[
 \PP\left(\left|\sum_j(x_j^2-N^{-1})L_{jj}\right|>b\right)
 \le C_b\left(\sqrt{T/d}+F_{N,J}(T)+d^{-1}\right)
\]
by \eqref{eqn:sampledDiagonalError}. At fixed $T$, the first and last
terms vanish as $N\to\infty$. Letting $T\to\infty$ and using
\eqref{eqn:massTail} for the minor $H^{(i)}$, we conclude that
\begin{equation}\label{eq:quadform}
 \sum_j(x_j^2-N^{-1})L_{jj}={\rm o}_{\PP}(1).
\end{equation}
For the off-diagonal sum, we use the second-moment estimate
\eqref{eqn:offDiagonalVariance}. Conditionally on $H^{(i)}$ and $E$,
the pair $(j,\ell)$ can contribute to the second moment only when
matched with $(j,\ell)$ or $(\ell,j)$, by independence and centering.
Thus
\[
\EE_x\left|\sum_{j\ne\ell}x_jL_{j\ell}x_\ell\right|^2
 \le \frac{2}{N^2}\tr L^*L .
\]
To average the right-hand side over $E$, write
$\tr L^*L=\sum_\nu|\lambda_\nu-E-\ii\eta|^{-2}$.
Each summand has conditional expectation at most
$\pi\|f\|_\infty/\eta$, so the second moment of the off-diagonal sum
is at most $C/(N\eta)={\rm o}(1)$.
Combining the two estimates gives
\[
 x^\top Lx=\frac1N\tr L+{\rm o}_{\PP}(1).
\]
To pass to the full column $x+b_0$, it therefore remains to estimate
$2b_0^\top Lx$ and $b_0^\top Lb_0$.

Since both have $b_0$ on the left, we prove a single estimate \eqref{eqn:incidentMean} that will also be used in Section~\ref{sec:loopEquations}. Let
$H_n$ be a minor with $n=N-{\rm O}(1)$ vertices and let
$b_0\deq\frac{p}{\sqrt{Np(1-p)}}\one\in\RR^n$. For any random vector $v$ with
$\EE\|v\|^2={\rm O}(1)$ such that $(H_n,v)$ is independent of $E$,
and any deterministic $\eta=\eta_N\ge0$, we claim that
\begin{equation}\label{eqn:incidentMean}
 b_0^\top(H_n-E-\ii\eta)^{-1}v={\rm o}_{\PP}(1).
\end{equation}

Since $b_0$ is a constant vector and every row of $\EE H_n$ sums to
$\theta\deq (n-1)p/\sqrt{Np(1-p)}$, we have $(\EE H_n)b_0=\theta b_0$. Write
$r=(H_n-\EE H_n)b_0$, so that $H_nb_0=\theta b_0+r$. For
$R=(H_n-z)^{-1}$, the identity $H_nR=I_n+zR$ gives
\[
 b_0^\top Rv=\frac{b_0^\top v-r^\top Rv}{\theta-z}.
\]
The denominator grows in modulus since $\theta\asymp\sqrt d\to\infty$
and $E\in I$. It therefore suffices to show that the numerator is
bounded in probability.

First, $\|b_0\|^2=np/[N(1-p)]\le1$, so $b_0^\top v$ has bounded
second moment. To estimate $r^\top Rv$, observe that $r_j$ is $p/\sqrt{Np(1-p)}$
times the centered sum of row $j$ of $H_n$. Each row sum has variance
$(n-1)/N$, whence
\[
 \EE\|r\|^2=\frac{n-1}{N}\|b_0\|^2\le1.
\]
Next, condition on $(H_n,v)$ and write $(\lambda_\nu,u_\nu)$ for the
eigenpairs of $H_n$. By spectral decomposition,
\[
 r^\top Rv=\sum_{\nu=1}^n
 \frac{(r^\top u_\nu)(u_\nu^\top v)}{\lambda_\nu-z},
 \qquad
 \sum_{\nu=1}^n |r^\top u_\nu|\,|u_\nu^\top v|
 \le \|r\|\|v\|.
\]
Applying \eqref{eqn:weakCauchy} to this sum, using the density bound
for $E$, and then averaging over $(H_n,v)$ gives, for every $t>0$,
\[
 \PP\bigl(|r^\top Rv|>t\bigr)
 \le \frac{C\|f\|_\infty}{t}\,\EE[\|r\|\|v\|]
 \le \frac{C}{t}.
\]
Thus $r^\top Rv$ is bounded in probability as well, proving
\eqref{eqn:incidentMean}. Taking $H_n=H^{(i)}$ and applying this
estimate first with $v=x$ and then with $v=b_0$ gives
$b_0^\top Lx={\rm o}_{\PP}(1)$ and $b_0^\top Lb_0={\rm o}_{\PP}(1)$.

Finally, eigenvalue interlacing gives
$|N^{-1}\tr L-m_N(z)|\le C/(N\eta)$ and thus altogether
\[
 (x+b_0)^\top L(x+b_0)=m_N(z)+{\rm o}_{\PP}(1).
\]
\\[2mm]
\noindent\emph{Step 2. The equation for the trace.}
Since the spectral measures of $G_{ii}(z)$ and $m_N(z)$ both have
mass one, \eqref{eqn:weakCauchy} and the density bound for $E$ give
\[
 \PP(|G_{ii}(z)|>M)+\PP(|m_N(z)|>M)\le C/M.
\]
Thus both quantities are bounded in probability. By the Schur
complement formula and Step~1,
\begin{equation}\label{eqn:approximateSchur}
 (z+m_N)G_{ii}+1
 =\bigl(m_N-(x+b_0)^\top L(x+b_0)\bigr)G_{ii}
 ={\rm o}_{\PP}(1).
\end{equation}
By symmetry, \eqref{eqn:approximateSchur} holds at each sampled vertex.
A union bound and averaging give $(z+m_N)\overline G_k+1
={\rm o}_{\PP}(1)$ for \emph{fixed} $k$, where
$\overline G_k=k^{-1}\sum_{\ell=1}^k G_{j_\ell j_\ell}$.
Since $z+m_N$ is bounded in probability, Lemma~\ref{lem:sampledTrace}
allows us to replace $\overline G_k$ by $m_N$ as $N\to\infty$ and
then $k\to\infty$. Thus $m_N^2+zm_N+1={\rm o}_{\PP}(1)$.

Bulk stability of the semicircle equation now gives
$m_N-\scm={\rm o}_{\PP}(1)$ and then, by \eqref{eqn:approximateSchur}, also 
$G_{ii}-\scm={\rm o}_{\PP}(1)$. Since $\scm(E+\ii\eta)\to\gamma(E)$
uniformly on $I$, this proves \eqref{eqn:averagedLaw}.
\\[2mm]
\noindent\emph{Step 3. Integration over the energy.}
Set $g_j(e)\deq\im G_{jj}(e+\ii\eta)$. By  spectral
decomposition, $\int_\RR g_j(e)\,\dd e=\pi=\int_\RR a(e)\,\dd e$
for every $j$. Hence
\[
 \int_\RR |g_j(e)-a(e)|\,\dd e
 =2\int_\RR (a(e)-g_j(e))_+\,\dd e.
\]

Fix a compact interval $J\subset(-2,2)$ and take $j$ uniform on the
vertices and $E$ uniform on $J$, independently of each other and of $H$.
By \eqref{eqn:averagedLaw}, $(a(E)-g_j(E))_+$ converges to zero in
probability. Since it is bounded by $\|a\|_\infty$, it also converges
to zero in mean. Thus
\[
 \EE\frac1N\sum_j\int_J (a(e)-g_j(e))_+\,\dd e
 = |J|\,\EE\bigl[(a(E)-g_j(E))_+\bigr]\to0 .
\]
The integral of the deficit outside $J$ is at most
$\int_{\RR\setminus J}a(e)\,\dd e$, uniformly in $j$ and $N$.
Letting $J$ increase to $(-2,2)$ makes this bound tend to zero and
proves \eqref{eqn:integratedDiagonalLaw}.
\end{proof}

\section{The Green function on sampled vertices}
\label{sec:sampledBlock}
In this section we show that the microscopic field $s_N$ can be recovered from the Green function restricted
to $k$ uniformly sampled vertices. We first consider the eigenvalues within distance
$L/N$ of $E$, for fixed $L$. For these eigenvalues, the key estimate is
that the sampled coordinates, after rescaling, approximately preserve the
scalar products of the corresponding eigenvectors; see Lemma~\ref{lem:windowGram}. We then control the
contribution from the rest of the spectrum in Lemma~\ref{lem:blockTail}.

\begin{proposition}\label{prop:sampledBlock}
For the fields $s_N$ and $t_k$ in \eqref{eqn:microscopicTrace} and \eqref{eqn:sampledTransform}, the locally uniform approximation
\eqref{eqn:traceApproximation} holds.
\end{proposition}
Recall that $U=(e_{j_1},\ldots,e_{j_k})$, $a=a(E)$ and $\alpha=E/2$. A nonzero eigenvalue $u$ of $A_k$ contributes
$(u^{-1}-w)^{-1}$ to $t_k(w)$.
Write $y_\nu=x_\nu^{-1}$ and $v_\nu=\sqrt{N/k}\,U^\top u_\nu$. By the spectral decomposition, we have
\[
 A_k=\frac{\alpha}{ka}I_k+\sum_\nu y_\nu v_\nu v_\nu^\top .
\]
Let $W_L=\{\nu:N|\lambda_\nu-E|\le L\}$. Restricting the spectral sum
for $A_k$ to the eigenvalues in this window gives the truncation
$A_k^{[L]}=\sum_{\nu\in W_L}y_\nu v_\nu v_\nu^\top$. Conditionally on the graph, integration
against the density of $E$ gives
\begin{equation}\label{eqn:windowBounds}
 \EE_E |W_L|\le CL,\qquad
 \PP_E\!\left(\min_\nu N|\lambda_\nu-E|<\delta\right)\le C\delta,\qquad
 \EE_E\sum_{\nu\notin W_L}|y_\nu|^2\le \frac{C}{L},
\end{equation}
where the second bound follows from $ \PP_E\bigl(N|\lambda_\nu-E|\le r\bigr)
 \le \frac{2r}{N}\|f\|_\infty$, together with a union bound, and the last bound uses $\inf_I a>0$ and the integral of $t^{-2}$ over $|t|>L/N$.

\begin{lemma}[Contribution from outside the window]\label{lem:blockTail}
For every $b>0$,
\[
 \lim_{L\to\infty}\limsup_{k\to\infty}\limsup_{N\to\infty}
 \PP \bigl(\|A_k-A_k^{[L]}\|_{\HS}>b\bigr)=0 .
\]
\end{lemma}
\begin{proof}
By the spectral decomposition, we have
\[
 A_k-A_k^{[L]}
 =\frac{\alpha}{ka}I_k
  +\frac{1}{ka}U^\top
   \left(\sum_{\nu\notin W_L}
   \frac{u_\nu u_\nu^\top}{\lambda_\nu-E}\right)U.
\]
We first estimate the off-diagonal entries. Condition on $H$ and $E$
and average over $U$. For each $h\ne m$, sampling without replacement
makes $(j_h,j_m)$ uniform among the $N(N-1)$ ordered pairs of distinct
vertices. Summing over the $k(k-1)$ choices of $(h,m)$, we obtain
\[
\begin{aligned}
 \EE_U\sum_{h\ne m}|(A_k-A_k^{[L]})_{hm}|^2
 &=
 \frac{k(k-1)}{k^2a^2N(N-1)}
 \sum_{i\ne j}
 \left|
 \sum_{\nu\notin W_L}
 \frac{u_\nu(i)u_\nu(j)}{\lambda_\nu-E}
 \right|^2\\
 &\le
 \frac{1}{a^2N(N-1)}
 \sum_{\nu\notin W_L}\frac{1}{(\lambda_\nu-E)^2}=\frac{N}{N-1}\sum_{\nu\notin W_L}|y_\nu|^2.
\end{aligned}
\]
In the inequality, we included the terms with $i=j$ and used the
orthonormality of the eigenvectors. Averaging over $H$ and $E$ and
using \eqref{eqn:windowBounds}, we find
\begin{align}\label{e:est1}
 \EE\sum_{h\ne m}|(A_k-A_k^{[L]})_{hm}|^2
 \le \frac{C}{L}.
\end{align}

For the diagonal entries, fix a compact bulk interval $J$ containing
$I$ in its interior. We first consider the eigenvalues in $J$.
Condition on $H$. For each $\lambda_\nu\in J$, split the vector
$k^{-1}(|u_\nu(j_h)|^2)_{h=1}^k$ according to whether
$N|u_\nu(j_h)|^2\le T$ or $N|u_\nu(j_h)|^2>T$. Since each sampled
vertex is uniform, the first part satisfies
\[
\begin{aligned}
 \EE_U\left\|
 \frac1k\left(
 |u_\nu(j_h)|^2
 \one_{\{N|u_\nu(j_h)|^2\le T\}}
 \right)_{h=1}^k
 \right\|_2^2
 =
 \frac{1}{kN}\sum_{i=1}^N
 |u_\nu(i)|^4\one_{\{N|u_\nu(i)|^2\le T\}}\le
 \frac{T}{kN^2}\sum_{i=1}^N|u_\nu(i)|^2
 =\frac{T}{kN^2}.
\end{aligned}
\]
For the second part, the Euclidean norm is at most the sum of the
coordinates. By the definition of $h_\nu(T)$ from \eqref{eqn:largeCoordinateMass}, we have
\[
 \EE_U\left\|
 \frac1k\left(
 |u_\nu(j_h)|^2
 \one_{\{N|u_\nu(j_h)|^2>T\}}
 \right)_{h=1}^k
 \right\|_2
 \le
 \frac1N\sum_{i=1}^N
 |u_\nu(i)|^2\one_{\{N|u_\nu(i)|^2>T\}}
 =\frac{h_\nu(T)}{N}.
\]
Combining these bounds with Cauchy--Schwarz and the triangle inequality,
we obtain
\begin{equation}\label{eqn:diagonalTail}
 \EE_U\left\|
 \frac1k\left(|u_\nu(j_h)|^2\right)_{h=1}^k
 \right\|_2
 \le \frac1N\left(\sqrt{T/k}+h_\nu(T)\right).
\end{equation}
The total variation of the vector-valued measure
$
 \frac1k\sum_{\lambda_\nu\in J}
 \left(|u_\nu(j_h)|^2\right)_{h=1}^k\delta_{\lambda_\nu}
$
is at most the sum of the Euclidean norms of its atomic weights.
Using \eqref{eqn:diagonalTail} and the definition of $F_{N,J}(T)$ from \eqref{eqn:bulkMass},
we find
\[
 \EE\left\|
 \frac1k\sum_{\lambda_\nu\in J}
 \left(|u_\nu(j_h)|^2\right)_{h=1}^k\delta_{\lambda_\nu}
 \right\|_{\TV}
 \le \sqrt{T/k}+F_{N,J}(T).
\]

This measure is determined by $H$ and $U$, which are independent of
$E$. We apply the truncated version of \eqref{eqn:weakCauchy}
conditionally on $H$ and $U$, with cutoff $L/N$. Since the density
of $E$ is bounded and $\inf_{E\in I}a(E)>0$, averaging over $H$ and
$U$ gives, for every $b>0$,
\begin{align}\label{e:est2}
 \PP\left(
 \left\|
 \left(
 \frac1{ka}
 \sum_{\substack{\nu\notin W_L\\\lambda_\nu\in J}}
 \frac{|u_\nu(j_h)|^2}{\lambda_\nu-E}
 \right)_{h=1}^k
 \right\|_2>b
 \right)
 \le C_b\left(\sqrt{T/k}+F_{N,J}(T)\right).
\end{align}
The bound is uniform in $L$.

For the eigenvalues outside $J$, we use $|\lambda_\nu-E|\ge\operatorname{dist}(I,J^c)$ to obtain
\begin{align}\label{e:est3}
 \left|
 \frac1{ka}
 \sum_{\substack{\nu\notin W_L\\\lambda_\nu\notin J}}
 \frac{|u_\nu(j_h)|^2}{\lambda_\nu-E}
 \right|
 \le
 \frac{1}{ka\,\operatorname{dist}(I,J^c)}
 \sum_{\nu=1}^N|u_\nu(j_h)|^2
 \le \frac{C}{k}.
\end{align}
Thus, their contribution to the Euclidean norm of the diagonal is at most
$Ck^{-1/2}$. The scalar shift satisfies the same bound:
\begin{align}\label{e:est4}
 \left\|\frac{\alpha}{ka}I_k\right\|_{\HS}
 =\frac{|\alpha|}{a\sqrt{k}}
 \le \frac{C}{\sqrt{k}}.
\end{align}

Combining \eqref{e:est1}, \eqref{e:est2}, \eqref{e:est3} and \eqref{e:est4}, for fixed $b>0$ and all sufficiently large $k$, the triangle
inequality and Markov's inequality now give
\[
 \PP\left(\|A_k-A_k^{[L]}\|_{\HS}>b\right)
 \le \frac{C}{Lb^2}
      +C_b\left(\sqrt{T/k}+F_{N,J}(T)\right).
\]
Taking the limsup as $N\to\infty$, then the limsup as $k\to\infty$,
and finally letting $T\to\infty$, we obtain from
\eqref{eqn:massTail} that
\[
 \limsup_{k\to\infty}\limsup_{N\to\infty}
 \PP\left(\|A_k-A_k^{[L]}\|_{\HS}>b\right)
 \le \frac{C}{Lb^2}.
\]
Letting $L\to\infty$ completes the proof.
\end{proof}

\begin{lemma}[Gram matrix in a finite window]\label{lem:windowGram}
Fix $L>0$ and let $\Gamma_L=(v_\mu^\top v_\nu)_{\mu,\nu\in W_L}$.
For every $\eps>0$,
\[
 \lim_{k\to\infty}\limsup_{N\to\infty}
 \PP\bigl(\|\Gamma_L-I_{|W_L|}\|_{\mathrm{HS}}>\eps\bigr)=0,
 \qquad
 \|\Gamma_L-I_{|W_L|}\|_{\mathrm{HS}}^2
 =\sum_{\mu,\nu\in W_L}|v_\mu^\top v_\nu-\delta_{\mu\nu}|^2.
\]
\end{lemma}
\begin{proof}
By \eqref{eqn:windowBounds} and Markov's inequality, we have
$\PP(|W_L|>M)\le CL/M$. We first estimate the entries of $\Gamma_L$
conditionally on $H$ and $E$. For $\mu,\nu\in W_L$, we have
\[
 v_\mu^\top v_\nu
 =\frac1k\sum_{h=1}^k Nu_\mu(j_h)u_\nu(j_h).
\]
Since each $j_h$ is uniform over the vertices, orthonormality gives
$
 \EE_U[v_\mu^\top v_\nu]
 =\sum_{i=1}^N u_\mu(i)u_\nu(i)
 =\delta_{\mu\nu}.
$

To bound the variance, we first restrict the summands to vertices at which both squared coordinates are at
most $T/N$. The second moment of a truncated summand satisfies
\[
\begin{aligned}
 &\EE_U\left[
 N^2|u_\mu(j_h)|^2|u_\nu(j_h)|^2
 \one_{\{N|u_\mu(j_h)|^2\le T,\,
          N|u_\nu(j_h)|^2\le T\}}
 \right]\\
 &\qquad=
 N\sum_{i=1}^N |u_\mu(i)|^2|u_\nu(i)|^2
 \one_{\{N|u_\mu(i)|^2\le T,\,
          N|u_\nu(i)|^2\le T\}}\le T\sum_{i=1}^N|u_\nu(i)|^2=T.
\end{aligned}
\]
For sampling without replacement, the variance of the sample mean
is at most $1/k$ times the variance of one draw. Thus, the variance of
the truncated average is at most $T/k$. By
Cauchy--Schwarz, its expected absolute deviation from its
conditional mean is at most $\sqrt{T/k}$.

We next estimate the discarded terms, where at least one squared coordinate is bigger than $T/N$. By Cauchy--Schwarz and
normalization of $u_\nu$, we have
\[
 \sum_{i=1}^N |u_\mu(i)u_\nu(i)|
 \one_{\{N|u_\mu(i)|^2>T\}}
 \le \sqrt{h_\mu(T)}.
\]
The same estimate with $\mu$ and $\nu$ interchanged holds. Combining the above estimates, we obtain
\begin{align}\label{e:absolute_mean}
 \EE_U\left|v_\mu^\top v_\nu-\delta_{\mu\nu}\right|
 \le \sqrt{T/k}
      +2\sqrt{h_\mu(T)}+2\sqrt{h_\nu(T)}.
\end{align}

For fixed $L$ and sufficiently large $N$, every eigenvalue indexed
by $W_L$ belongs to $J$, since $I\subset\operatorname{int}J$.
Conditionally on $H$, each eigenvalue lies within $L/N$ of $E$
with probability at most $2L\|f\|_\infty/N$. It follows that
\[
 \EE\sum_{\nu\in W_L}h_\nu(T)
 \le \frac{2L\|f\|_\infty}{N}
      \EE\sum_{\lambda_\nu\in J}h_\nu(T)
 =2L\|f\|_\infty F_{N,J}(T).
\]

On $|W_L|\le M$, using \eqref{e:absolute_mean} we find
\[
\begin{aligned}
 \EE_U\|\Gamma_L-I_{|W_L|}\|_{\mathrm{HS}}
 &\le
 \sum_{\mu,\nu\in W_L}
 \EE_U\left|v_\mu^\top v_\nu-\delta_{\mu\nu}\right|\le
 |W_L|^2\sqrt{T/k}
 +4|W_L|\sum_{\nu\in W_L}\sqrt{h_\nu(T)}\\
 &\le
 M^2\sqrt{T/k}
 +4M^{3/2}
 \left(\sum_{\nu\in W_L}h_\nu(T)\right)^{1/2}.
\end{aligned}
\]
The event $|W_L|\le M$ is determined by $H$ and $E$. Averaging
over these variables and applying Cauchy--Schwarz gives
\[
 \EE\left[
 \one_{\{|W_L|\le M\}}
 \|\Gamma_L-I_{|W_L|}\|_{\mathrm{HS}}
 \right]
 \le
 M^2\sqrt{T/k}
 +4M^{3/2}\sqrt{CLF_{N,J}(T)}.
\]
By Markov's inequality, we conclude that
\[
\begin{aligned}
 \PP\left(\|\Gamma_L-I_{|W_L|}\|_{\mathrm{HS}}>\eps\right)
 &\le
 \PP(|W_L|>M)
 +\frac1\eps\EE\left[
 \one_{\{|W_L|\le M\}}
 \|\Gamma_L-I_{|W_L|}\|_{\mathrm{HS}}
 \right]\\
 &\le
 \frac{CL}{M}
 +\frac{M^2}{\eps}\sqrt{T/k}
 +\frac{4M^{3/2}}{\eps}\sqrt{CLF_{N,J}(T)}.
\end{aligned}
\]
Keeping $L$, $M$, and $T$ fixed, we first take the limsup as
$N\to\infty$ and then the limsup as $k\to\infty$. We then let
$T\to\infty$ and use \eqref{eqn:massTail}. The resulting bound is
$CL/M$, which tends to zero as $M\to\infty$.
\end{proof}

We now conclude this section with the proof of Proposition~\ref{prop:sampledBlock}.
\begin{proof}[Proof of Proposition~\ref{prop:sampledBlock}]
At $w=0$, we have
\begin{align}\label{e:diffat0}
 \tr A_k-s_N(0)
 =\frac1a\left(
 \frac1k\sum_{h=1}^kG_{j_hj_h}(E)-m_N(E)
 \right).
\end{align}
Lemma~\ref{lem:sampledTrace}
implies that this difference tends to zero in probability in the
order of limits in \eqref{eqn:traceApproximation}. We compare the
increments using the identities
\begin{align}\label{e:increase}
 t_k(w)-t_k(0)
 =w\,\tr\left[A_k^2(I_k-wA_k)^{-1}\right],
 \qquad
 s_N(w)-s_N(0)
 =\sum_{\nu=1}^N\frac{wy_\nu^2}{1-wy_\nu}.
\end{align}

Fix a compact set $K\subset\CC\setminus\RR$. For any $u\in\RR$
and any two real symmetric matrices $B_1,B_2$ of the same size, we have
\begin{equation}\label{eqn:traceIncrement}
\begin{aligned}
 &\sup_{w\in K}\left|\frac{wu^2}{1-wu}\right|
 \le C_Ku^2,\\
 &\sup_{w\in K}\left|
 w\,\tr\left[
 B_1^2(I-wB_1)^{-1}-B_2^2(I-wB_2)^{-1}
 \right]\right|\le C_K\|B_1-B_2\|_{\HS}
 \left(\|B_1\|_{\HS}+\|B_2\|_{\HS}\right).
\end{aligned}
\end{equation}

We first compare the increments \eqref{e:increase} in a fixed window $W_L$.
Applying polar decomposition to the matrix with columns
$v_\nu$, $\nu\in W_L$, shows that
\[
 A_k^{[L]}
 \quad\text{and}\quad
 \Gamma_L^{1/2}
 \operatorname{diag}(y_\nu)_{\nu\in W_L}
 \Gamma_L^{1/2}
\]
have the same nonzero eigenvalues, counted with multiplicity.

Restrict to the event
\begin{align}\label{e:restriction}
 |W_L|\le M, \quad
 \min_\nu N|\lambda_\nu-E|\ge\delta,\quad 
 \|\Gamma_L-I_{|W_L|}\|_{\HS}\le1.
\end{align}
On this event, we have
$
 \|\operatorname{diag}(y_\nu)_{\nu\in W_L}\|
 \le C/\delta$ and $
 \|\operatorname{diag}(y_\nu)_{\nu\in W_L}\|_{\HS}
 \le C\sqrt M/\delta.
$
Since $\Gamma_L$ is positive semidefinite, we have
\[
 \|\Gamma_L^{1/2}-I_{|W_L|}\|_{\HS}
 \le \|\Gamma_L-I_{|W_L|}\|_{\HS}.
\]
Expanding the difference of the two matrices below and using
$\|\Gamma_L^{1/2}\|\le\sqrt2$, we obtain
\[
 \left\|
 \Gamma_L^{1/2}
 \operatorname{diag}(y_\nu)_{\nu\in W_L}
 \Gamma_L^{1/2}
 -\operatorname{diag}(y_\nu)_{\nu\in W_L}
 \right\|_{\HS}
 \le C_\delta\|\Gamma_L-I_{|W_L|}\|_{\HS}.
\]
Both matrices have Hilbert--Schmidt norms bounded by $C_{M,\delta}$.
Applying \eqref{eqn:traceIncrement} with
\[
 B_1=\Gamma_L^{1/2}
 \operatorname{diag}(y_\nu)_{\nu\in W_L}\Gamma_L^{1/2},\qquad
 B_2=\operatorname{diag}(y_\nu)_{\nu\in W_L}
\]
gives
\[
\begin{aligned}
 &\sup_{w\in K}\left|
 w\,\tr\left[
 (A_k^{[L]})^2(I_k-wA_k^{[L]})^{-1}
 \right]
 -\sum_{\nu\in W_L}\frac{wy_\nu^2}{1-wy_\nu}
 \right|\le
 C_{K,M,\delta}\|\Gamma_L-I_{|W_L|}\|_{\HS}.
\end{aligned}
\]
By Lemma~\ref{lem:windowGram}, the right-hand side tends to zero
in probability as $N\to\infty$ and then $k\to\infty$.
The probability that either of the first two restrictions in \eqref{e:restriction} fails
is at most $CL/M+C\delta$, by \eqref{eqn:windowBounds}, and the
third restriction holds with probability tending to one.
Letting $M\to\infty$ and $\delta\downarrow0$, we conclude that,
for each fixed $L$,
\begin{align}\label{e:fixed_window}
 \sup_{w\in K}\left|
 w\,\tr\left[
 (A_k^{[L]})^2(I_k-wA_k^{[L]})^{-1}
 \right]
 -\sum_{\nu\in W_L}\frac{wy_\nu^2}{1-wy_\nu}
 \right|
 \to0
\end{align}
in probability in the order of limits in
\eqref{eqn:traceApproximation}.

To remove the window restriction, we first bound the
Hilbert--Schmidt norm of $A_k^{[L]}$. The identity of nonzero
eigenvalues above implies that
\[
 \|A_k^{[L]}\|_{\HS}
 \le
 \|\Gamma_L\|
 \left(\sum_{\nu\in W_L}y_\nu^2\right)^{1/2}
 \le
 \|\Gamma_L\|
 \left(\sum_{\nu=1}^Ny_\nu^2\right)^{1/2}.
\]
Next we show that the sum $\sum_{\nu=1}^Ny_\nu^2$ is tight uniformly in $N$. Indeed, when
$W_\delta$ is empty, this sum equals the sum over
$\nu\notin W_\delta$. By Markov's inequality and
\eqref{eqn:windowBounds}, we have
\[
\begin{aligned}
 \PP\left(\sum_{\nu=1}^Ny_\nu^2>b\right)
 \le
 \PP(W_\delta\ne\varnothing)
 +\frac1b\EE\sum_{\nu\notin W_\delta}y_\nu^2\le C\delta+\frac{C}{b\delta}.
\end{aligned}
\]
Taking $\delta=b^{-1/2}$ proves the claimed tightness.
For each fixed $L$, Lemma~\ref{lem:windowGram} also implies that
$\|\Gamma_L\|\le2$ with probability tending to one as
$N\to\infty$ and then $k\to\infty$.
It follows that $\|A_k^{[L]}\|_{\HS}$ is tight uniformly in $L$
after these two limits are taken.

By the triangle inequality,
$
 \|A_k\|_{\HS}+\|A_k^{[L]}\|_{\HS}
 \le
 \|A_k-A_k^{[L]}\|_{\HS}
 +2\|A_k^{[L]}\|_{\HS}.
$
Combining this bound with Lemma~\ref{lem:blockTail}, the preceding
tightness estimate, and \eqref{eqn:traceIncrement} with $B_1=A_k$, $B_2=A_k^{[L]}$, we get that
\begin{align}\label{e:out1}
    \sup_{w\in K}\left|
 w\,\tr\left[
 A_k^2(I_k-wA_k)^{-1}
 -(A_k^{[L]})^2(I_k-wA_k^{[L]})^{-1}
 \right]\right| \to0
\end{align}
in probability as $N\to\infty$, then
$k\to\infty$, and finally $L\to\infty$.

For the scalar increment, \eqref{eqn:traceIncrement} and
\eqref{eqn:windowBounds} give
\begin{align}\label{e:out2}
 \EE\sup_{w\in K}\left|
 \sum_{\nu\notin W_L}\frac{wy_\nu^2}{1-wy_\nu}
 \right|
 \le
 C_K\EE\sum_{\nu\notin W_L}y_\nu^2
 \le \frac{C_K}{L}.
\end{align}
Combining the comparison in the fixed window \eqref{e:fixed_window} with these two
bounds \eqref{e:out1} and \eqref{e:out2}, we obtain
\[
 \sup_{w\in K}
 \left|
 \bigl(t_k(w)-t_k(0)\bigr)
 -\bigl(s_N(w)-s_N(0)\bigr)
 \right|
 \to0
\]
in probability as $N\to\infty$ and then $k\to\infty$.
Adding the comparison \eqref{e:diffat0} at $w=0$ proves
\eqref{eqn:traceApproximation}.
\end{proof}

\section{Microscopic loop equations on sampled vertices}\label{sec:loopEquations}
In this section we derive the loop equations for $t_k(w)=\tr R_w$ at fixed $k\ge2$, up to an error of order $1/k$; see Proposition~\ref{prop:sampledHierarchy} below. The derivation rests on two asymptotic symmetries, established in Lemma~\ref{lem:blockInvariance}. First, the law of the sampled block $K_+ = U^\top G(E)U$ is asymptotically invariant under orthogonal conjugation. Second, the same holds for the block $K_-$ obtained by deleting the last sampled vertex and replacing its coordinate vector with its column of $H$. The Schur complement formula expresses $K_+$ as a function of $K_-$ and $E$. Under this map, an infinitesimal rotation of $K_-$ becomes an infinitesimal rotation of $K_+$ plus an additional term; see \eqref{eqn:blockDerivative}. The expectation of the former vanishes by the first symmetry, and that of their sum by the second. Evaluating the additional term on trace observables gives the loop equations for $t_k$.

\subsection{Orthogonal invariance of the two blocks.\ }\label{sec:blockInvariance}
Recall that $j_1,\ldots,j_k$ are sampled uniformly without replacement, independently of $(H,E)$, and that $U=(e_{j_1},\ldots,e_{j_k})$. Let $G_0\deq (H^{(j_k)}-E)^{-1}$ be the Green function of the minor obtained by deleting $j_k$, let $U_0\deq (e_{j_1},\ldots,e_{j_{k-1}})$ consist of the coordinate vectors of the other sampled vertices in this minor, and let $b\deq (H_{ij_k})_{i \neq j_k}$ be the column of edge weights joining $j_k$ to the remaining vertices, which is independent of $H^{(j_k)}$. We set
\begin{equation} \label{eqn:def_K+_}
 K_+\deq U^\top G(E)U,\qquad K_-\deq [U_0,b]^\top G_0[U_0,b].
\end{equation}
Both blocks are expressed through quadratic forms of the Green function of a minor in columns of $H$ that are independent of this minor: $K_-$ by definition, and $K_+$ by the Schur complement formula after deleting all sampled vertices. The following lemma allows us to replace such columns by Gaussian vectors. It also covers signed vectors supported on $B$ sampled vertices, which we use in the proof of Lemma~\ref{lem:blockInvariance} to relate $b$ to a coordinate vector.

\begin{lemma}[Gaussian comparison]\label{lem:gaussianComparison}
Let $H_n$ be the $n \times n$ principal minor of $H$ obtained by deleting a fixed number of vertices chosen independently of the graph, so that $n=N+{\rm O}(1)$, and let $G_c\deq (H_n-E)^{-1}$. Let $V$ be a random $n\times(k_1+k_2)$ matrix, with $k_1$ and $k_2$ fixed, independent of $(H_n,E)$ and of the following form. Its first $k_1$ columns are the coordinate vectors of distinct vertices sampled uniformly. Its other $k_2$ columns are independent of each other and of these vertices, and each of them is of one of the following types:
\begin{enumerate}
\item the centered edge weights joining one of the deleted vertices to the remaining vertices, different columns corresponding to different deleted vertices;
\item a centered Gaussian vector with covariance $I_n/N$;
\item a vector supported on $B$ vertices sampled uniformly without replacement, whose nonzero entries have magnitude $\sqrt{n/(NB)}$ and independent, equally likely signs.
\end{enumerate}
We call these Bernoulli, Gaussian and signed columns, respectively; all three types have covariance $I_n/N$. Let $V_g$ be obtained from $V$ by replacing its last $k_2$ columns by independent centered Gaussian vectors with covariance $I_n/N$, independent of everything else. If there is no signed column, the bounded Lipschitz distance between the laws of $(E,V^\top G_cV)$ and $(E,V_g^\top G_cV_g)$ tends to zero as $N\to\infty$. If there is a signed column, the $\limsup$ of this distance as $N\to\infty$ tends to zero as $B\to\infty$. Both conclusions remain true if the Bernoulli columns are not centered.
\end{lemma}
\begin{proof}
Throughout the proof, $\lambda_1\le\cdots\le\lambda_n$ and $u_1,\ldots,u_n$ denote the eigenvalues and a real orthonormal eigenbasis of $H_n$, and $v,v'$ denote columns of $V$ or $V_g$. We call the columns of types (i)--(iii) \emph{random columns}. Fix $L>0$ and let $W_L\deq \{\nu:N|\lambda_\nu-E|\le L\}$. We first take the Bernoulli columns to be centered, and treat the eigenvalues in $W_L$ and the remaining eigenvalues separately.

\emph{Eigenvalues near $E$.} With $z_\nu(v)\deq \sqrt N\,u_\nu^\top v$, the contribution of $W_L$ to $v^\top G_cv'$ is
\[
 \sum_{\nu\in W_L}\frac{z_\nu(v)z_\nu(v')}{N(\lambda_\nu-E)}.
\]
We condition on $H_n$ and $E$. For a Gaussian column $v$, the variables $z_\nu(v)$ are independent standard Gaussians. To obtain the same limit for the Bernoulli and signed columns, we verify the Lindeberg condition using Proposition~\ref{prop:eigenvectorMass}. On $|W_L|\le m$, let $a_i\deq (u_\nu(i))_{\nu\in W_L}$, so that
\[
 (z_\nu(v))_{\nu\in W_L}=\sum_i\xi_i,\qquad\quad \xi_i=\sqrt N\,v(i)a_i,\qquad\quad \sum_ia_ia_i^\top=I_{|W_L|},
\]
and define the Lindeberg sum
\[
 \mathcal L_\eps\deq \sum_i\EE\big[\|\xi_i\|^2\one_{\{\|\xi_i\|>\eps\}}\,\big|\,H_n,E\big].
\]
If $N\|a_i\|^2>t$, the largest squared coordinate of $a_i$ is at least $\|a_i\|^2/m$ and hence exceeds $t/(Nm)$. Summing over $i$ gives
\begin{equation}\label{eqn:lindebergMass}
 \sum_i\|a_i\|^2\one_{\{N\|a_i\|^2>t\}}
 \le m\sum_{\nu\in W_L}h_\nu(t/m).
\end{equation}
For a centered Bernoulli column, $|v(i)|\le C/\sqrt d$ and $N\EE v(i)^2=1$. Thus $\|\xi_i\|>\eps$ only if $N\|a_i\|^2>c\eps^2d$, and $\mathcal L_\eps$ is at most the left-hand side of \eqref{eqn:lindebergMass} with $t=c\eps^2d$. For a signed column, we first draw the $B$ sites with replacement. A draw at vertex $i$ contributes a summand $\pm\sqrt{n/B}\,a_i$. These $B$ summands are independent, their covariances sum to the identity, and $\mathcal L_\eps$ is at most the left-hand side of \eqref{eqn:lindebergMass} with $t=c\eps^2B$. Conditioning on distinct sites, an event of probability $1-{\rm O}(B^2/N)$, gives the original sampling rule.

Conditionally on $H_n$, each eigenvalue lies within $L/N$ of $E$ with probability at most $CL/N$. Hence, for fixed $L$ and all large $N$,
\[
 \EE\sum_{\nu\in W_L}h_\nu(T)\le CLF_{N,J}(T),
\]
and \eqref{eqn:lindebergMass} and \eqref{eqn:massTail} imply that $\mathcal L_\eps\to0$ in probability, where for a signed column we take $N\to\infty$ and then $B\to\infty$. To make the comparison quantitative, we use Lindeberg's replacement bound. Conditionally on $H_n$ and $E$, on the event $\{|W_L|=m'\}$ with $m'\le m$, the $\xi_i$ are independent centered vectors in $\RR^{m'}$ whose covariances sum to $I_{m'}$ (for signed columns, as in the previous paragraph, we sample first with replacement to ensure independence, and condition on distinct sites after the comparison). Hence, for every $\eps\in(0,1]$ and every $\varphi\in C_b^3(\RR^{m'})$,
\[
 \Big|\EE\Big[\varphi\Big(\sum_i\xi_i\Big)\,\Big|\,H_n,E\Big]-\int\varphi\,\dd\mathcal N(0,I_{m'})\Big|
 \le C_{m'}\|\varphi\|_{C^3}\big(\eps+\mathcal L_\eps+\mathcal L_\eps^{1/2}\big).
\]
Since bounded Lipschitz functions can be approximated uniformly on compact sets by functions in $C_b^3$, the bounded Lipschitz distance between the conditional law of $(z_\nu(v))_{\nu\in W_L}$ and $\mathcal N(0,I_{m'})$ tends to zero in probability. For a signed column, any failure of this convergence as $N\to\infty$ and then $B\to\infty$ would persist along a sequence with $B\to\infty$ and $B^2/N\to0$, where the same argument applies.

The random columns are independent conditionally on $H_n$ and $E$, so the comparison holds for their projections jointly. The conditional expected squared norm of $(z_\nu(v))_{\nu\in W_L}$ is $|W_L|$ for a random column and $(N/n)|W_L|$ for a uniformly sampled coordinate vector. By Markov's inequality and \eqref{eqn:windowBounds}, which holds with the same proof for any real symmetric matrix of size $N+{\rm O}(1)$ independent of $E$, we may therefore bound these norms and $|W_L|$ from above, and $\min_\nu N|\lambda_\nu-E|$ from below, with probability arbitrarily close to one. Under these bounds, the contribution of $W_L$ to each entry of $V^\top G_cV$ is a Lipschitz function of the projections, with a constant independent of $N$. This gives the Gaussian comparison for the contribution of $W_L$.

\emph{Eigenvalues outside the window.} The eigenvalues outside $W_L$ contribute $v^\top G_{\rm out}v'$ to the entry indexed by $v,v'$, where
\[
 G_{\rm out}\deq \sum_{\nu\notin W_L}\frac{u_\nu u_\nu^\top}{\lambda_\nu-E}.
\]
If $v\ne v'$ are random columns then, by independence, their common covariance $I_n/N$, and \eqref{eqn:windowBounds},
\[
 \EE|v^\top G_{\rm out}v'|^2=\frac1{N^2}\EE\tr G_{\rm out}^2\le\frac{C}{L}.
\]
If $v'$ is instead a uniformly sampled coordinate vector, the same bound holds with $N^{-2}$ replaced by $(nN)^{-1}$. If $v'=v$ is a random column, we write
\[
 v^\top G_{\rm out}v-\frac1N\tr G_{\rm out}
 =\sum_{i\ne j}v(i)(G_{\rm out})_{ij}v(j)
  +\sum_i\bigl(v(i)^2-N^{-1}\bigr)(G_{\rm out})_{ii}.
\]
In the second moment of the first sum, only identical or reversed pairs of indices contribute, by independence and centering for Bernoulli and Gaussian columns, and by averaging over the signs for a signed column. In all three cases $\EE[v(i)^2v(j)^2]\le C/N^2$ for $i\ne j$, so this second moment is at most $CN^{-2}\EE\tr G_{\rm out}^2\le C/L$. The second sum is the error in sampling the diagonal of $G_{\rm out}$ with the weights $Z_i=v(i)^2$. We apply \eqref{eqn:sampledDiagonalError} to the truncated kernel with $y=L/N$, and with $s=d,N,B$ for Bernoulli, Gaussian and signed columns, respectively; for a signed column the weights have nonpositive covariances because the sites are sampled without replacement. By \eqref{eqn:massTail}, the second sum tends to zero in probability as $N\to\infty$, followed by $B\to\infty$ for a signed column.

\emph{Conclusion.} Conditionally on $H_n$, $E$ and the sampled coordinate vectors, the term $N^{-1}\tr G_{\rm out}$ and the entries of $V^\top G_{\rm out}V$ between coordinate vectors are the same before and after the Gaussian replacement. Adding them preserves the Lipschitz constant of the test function, so letting $L\to\infty$ proves the comparison for centered Bernoulli columns. Finally, by \eqref{eqn:incidentMean}, restoring the means of the Bernoulli columns changes $V^\top G_cV$ by a matrix that tends to zero in probability.
\end{proof}

\begin{lemma}\label{lem:blockInvariance}
For each fixed $k$, the pairs $(E,K_+)$ and $(E,K_-)$ are tight, and every subsequential limit $(E_*,K_*)$ of either pair, as $N\to\infty$, satisfies
\[
 (E_*,K_*) \stackrel{\rm d}{=} (E_*,OK_*O^\top)
 \qquad \text{for every $O$ in the orthogonal group $O(k)$}.
\]
\end{lemma}
\begin{proof}
Tightness follows from \eqref{eqn:weakCauchy}: conditionally on all variables except $E$, the spectral measure associated with two columns $v,v'$ has total variation at most $\|v\|\|v'\|$, and all the columns have bounded second moments.

For $K_+$, let $D\deq \{j_1,\ldots,j_k\}$, $G_c\deq (H^{(D)}-E)^{-1}$, $H_0\deq U^\top HU$ and $X\deq (H_{ij})_{i\notin D,\,j\in D}$. The Schur complement formula gives
\[
 K_+=\Sigma^{-1},\qquad\quad \Sigma=H_0-EI_k-X^\top G_cX,\qquad\quad \|H_0\|\le \frac{k}{\sqrt{Np(1-p)}}.
\]
If the columns of $X$ are replaced by independent Gaussian columns, then $X$ and $XO$ have the same law for every $O\in O(k)$. Since $k/\sqrt{Np(1-p)}\to0$, Lemma~\ref{lem:gaussianComparison} with $k_1=0$, $k_2=k$, and uncentered Bernoulli columns shows that every subsequential limit $(E_*,\Sigma_*)$ of $(E,\Sigma)$, which is tight by \eqref{eqn:weakCauchy}, has the same law as $(E_*,O\Sigma_*O^\top)$. The set of matrices whose smallest singular value is below $1/\rho$ is open, so the portmanteau theorem gives $\PP(\sigma_{\min}(\Sigma_*)<1/\rho)\le\liminf_N\PP(\|K_+\|>\rho)$, which tends to zero as $\rho\to\infty$ by tightness of $K_+$. Hence $\Sigma_*$ is almost surely invertible, and $(E,K_+)$ converges along the same subsequence to $(E_*,\Sigma_*^{-1})$, which inherits the invariance. The same argument applies to the Green function block of the minor $H^{(j_k)}$ on a fixed number of uniformly sampled vertices.

For $K_-$, let $K_-^{(B)}$ be obtained from the definition of $K_-$ in \eqref{eqn:def_K+_} by replacing $b$ with a signed column as in Lemma~\ref{lem:gaussianComparison}, for the minor $H^{(j_k)}$ with $k_1=k-1$ and $k_2=1$. With probability $1-{\rm O}(Bk/N)$, the support of the signed column is disjoint from $\{j_1,\ldots,j_{k-1}\}$. On this event, the signed column multiplied by $\sqrt{N/n}$ and the columns of $U_0$ are orthonormal and supported on $m=B+k-1$ sites, and every rotation of their span extends to a rotation of the $m$ coordinate directions of these sites, by acting as the identity on the orthogonal complement. By exchangeability, conditionally on the sites and signs, the Green function block of $H^{(j_k)}$ on these sites has, jointly with $E$, the same law as on $m$ uniformly sampled sites, and its subsequential limits are invariant by the result for $K_+$. Since $\sqrt{N/n}\to1$, tightness implies that, for fixed $B$, every subsequential limit of $(E,K_-^{(B)})$ is invariant under orthogonal conjugation.

To let $B\to\infty$, write $d_{\rm BL}$ for the bounded Lipschitz distance between laws. Fix $O\in O(k)$ and a function $\varphi$ with $\|\varphi\|_\infty+\|\varphi\|_{\rm Lip}\le1$, and set $\varphi_O(e,K)=\varphi(e,OKO^\top)$, which satisfies the same bound. Then
\[
 \big|\EE\varphi(E,K_-)-\EE\varphi_O(E,K_-)\big|
 \le 2d_{\rm BL}\big((E,K_-),(E,K_-^{(B)})\big)
 +\big|\EE\varphi(E,K_-^{(B)})-\EE\varphi_O(E,K_-^{(B)})\big|.
\]
For fixed $B$, the last term tends to zero as $N\to\infty$ by the preceding paragraph. By Lemma~\ref{lem:gaussianComparison}, the laws of $(E,K_-)$ and $(E,K_-^{(B)})$ are both close to the law obtained with a Gaussian column in place of $b$, so that the first term tends to zero as $N\to\infty$ and then $B\to\infty$. Hence, $\EE\varphi(E,K_-)-\EE\varphi_O(E,K_-)\to0$, which gives the invariance of every subsequential limit of $(E,K_-)$.
\end{proof}

\subsection{Differentiation under a plane rotation.\ }\label{sec:rotationDerivative}
Set $Y_\pm\deq (K_\pm+\alpha I_k)/a$, so that $A_k=Y_+/k$ in \eqref{eqn:sampledTransform}, and let $\Lambda_c\deq \operatorname{diag}(1,\ldots,1,\alpha)$ and $\Lambda_s\deq \operatorname{diag}(0,\ldots,0,a)$. Since $\alpha=E/2$ and $a=\sqrt{4-E^2}/2$, we have $\Lambda_c^2+\Lambda_s^2=I_k$. The Schur complement formula at $j_k$ expresses $Y_+$ in terms of $Y_-$ as
\begin{equation}\label{eqn:schurTransform}
 Y_+=\Phi\Psi^{-1},\qquad\quad \Phi=\Lambda_cY_- - \Lambda_s,\qquad\quad \Psi=\Lambda_sY_-+\Lambda_c.
\end{equation}
Indeed, with $K_0=U_0^\top G_0U_0$, $u=U_0^\top G_0b$ and $c=b^\top G_0b$, we have
\[
 K_-=\begin{pmatrix} K_0&u\\ u^\top&c \end{pmatrix},\qquad\quad
 K_+=\begin{pmatrix}
 K_0-uu^\top/(E+c)&u/(E+c)\\
 u^\top/(E+c)&-1/(E+c)
 \end{pmatrix},
\]
and $Y_+\Psi=\Phi$ follows by a direct computation using $\alpha^2+a^2=1$. Moreover, $\det\Psi=E+c$ is almost surely nonzero, since $E+c=0$ would make $E$ an eigenvalue of $H$, whereas $E$ is independent of $H$ and has a density.

Fix $h<k$, and let $J_0\deq e_he_k^\top-e_ke_h^\top$ and $S\deq e_he_k^\top+e_ke_h^\top$. We replace $Y_-$ in \eqref{eqn:schurTransform} by $O_tY_-O_t^\top$, where $O_t=\exp(tJ_0)$, and denote by a dot the derivative at $t=0$. Then
\begin{align}
 \dot Y_+&=\alpha[J_0,Y_+]+a(S+Y_+ S Y_+),\label{eqn:blockDerivative}\\
 \dot R_w&=\alpha[J_0,R_w]+ka\big(R_w S R_w+k^{-2}D_w S D_w\big),
 \qquad D_w\deq I_k+w R_w. \label{eqn:resolventDerivative}
\end{align}
To prove \eqref{eqn:blockDerivative}, note that $\Lambda_c^2+\Lambda_s^2=I_k$ implies $\Lambda_c\Psi-\Lambda_s\Phi=I_k$ and $\Lambda_c\Phi+\Lambda_s\Psi=Y_-$, i.e.
\[
 \Psi^{-1}=\Lambda_c-\Lambda_sY_+,\qquad\quad Y_-\Psi^{-1}=\Lambda_cY_++\Lambda_s.
\]
Differentiating $Y_+\Psi=\Phi$, and using $\dot Y_-=[J_0,Y_-]$ and the symmetry of $Y_\pm$, we therefore get
\[
 \dot Y_+=(\Lambda_c-Y_+\Lambda_s)\dot Y_-\Psi^{-1}
 =(\Lambda_c-Y_+\Lambda_s)J_0(\Lambda_cY_++\Lambda_s)-(Y_+\Lambda_c+\Lambda_s)J_0(\Lambda_c-\Lambda_sY_+),
\]
and \eqref{eqn:blockDerivative} follows from $\Lambda_cJ_0\Lambda_c=\alpha J_0$, $\Lambda_sJ_0\Lambda_s=0$ and $\Lambda_cJ_0\Lambda_s-\Lambda_sJ_0\Lambda_c=aS$. To prove \eqref{eqn:resolventDerivative}, recall that $R_w=A_k(I_k-wA_k)^{-1}$, so that $D_w=(I_k-wA_k)^{-1}$ commutes with $Y_+$ and $D_wY_+=kR_w$. Hence $\dot R_w=k^{-1}D_w\dot Y_+D_w$, and \eqref{eqn:resolventDerivative} follows from \eqref{eqn:blockDerivative} and $D_wJ_0R_w-R_wJ_0D_w=[J_0,R_w]$.

To pass to limiting laws, we need $R_w$ to be a bounded continuous function of $(E,K_-)$, even where $\Psi$ is singular. For every real symmetric $Y_-$ and $w\in\CC\setminus\RR$ we set
\begin{equation}\label{eqn:regularizedMatrix}
 R_w\deq \Phi(k\Psi-w\Phi)^{-1},
\end{equation}
which coincides with \eqref{eqn:sampledTransform} if $\Psi$ is invertible. The inverse in \eqref{eqn:regularizedMatrix} exists. Indeed, since $\Lambda_c$ and $\Lambda_s$ are diagonal with $\Lambda_c^2+\Lambda_s^2=I_k$, the matrix $\Phi^\top\Psi$ is symmetric and $\Phi^\top\Phi+\Psi^\top\Psi=I_k+Y_-^2$. If $(k\Psi-w\Phi)v=0$, then taking the imaginary part of $(\Phi v)^*(k\Psi-w\Phi)v=0$ gives $\Phi v=0$, from which we deduce $\Psi v=0$ and $v=0$. Thus, $R_w$ is a smooth function of $Y_-$. The bound $\|R_w\|\le|\im w|^{-1}$, which holds for invertible $\Psi$ because $A_k$ is real symmetric, and the formula \eqref{eqn:resolventDerivative} extend by continuity to every real symmetric $Y_-$. In particular, at fixed $k$, every polynomial $F$ in the entries of finitely many matrices $R_v$, $v\in\CC\setminus\RR$, is bounded together with its derivative along the rotation, so that $\EE F$ may be differentiated under the expectation.

For real symmetric $S$, let $\mathcal D_S$ denote the derivative with respect to $Y_+$ in the direction $k^{-1}(S+Y_+SY_+)$, which is linear in $S$. As in the proof of \eqref{eqn:resolventDerivative}, recalling \eqref{eqn:sampledTransform} and $A_k=Y_+/k$,
\[
 \mathcal D_S R_w=R_w S R_w+k^{-2}D_w S D_w.
\]
By \eqref{eqn:blockDerivative}, the derivative of a function of $(E,Y_+)$ along the rotation of $Y_-$ is $\alpha$ times its derivative under the conjugation $Y_+\mapsto \ee^{sJ_0}Y_+\ee^{-sJ_0}$ at $s=0$ plus $ka$ times its $\mathcal D_S$-derivative, where $S=e_he_k^\top+e_ke_h^\top$.

By a \emph{limiting law at fixed $k$} we mean the law of a subsequential limit of $(E,K_-,K_+)$ as $N\to\infty$; this triple is tight by Lemma~\ref{lem:blockInvariance}. We call the matrices $R_w$, $w\in\CC\setminus\RR$, \emph{regularized matrices}. By \eqref{eqn:sampledTransform} and \eqref{eqn:regularizedMatrix}, each of them is a bounded continuous function of $(E,K_+)$ and of $(E,K_-)$, since $a(E)\ge\inf_Ia>0$. These two functions agree for every $N$, and hence in every limiting law. We claim that, in every limiting law at fixed $k$, every polynomial $F$ in the entries of finitely many regularized matrices satisfies
\begin{equation}\label{eqn:rotationIdentity}
 \EE\,\mathcal D_S F=0\qquad\text{for every real symmetric $S$ with }\tr S=0.
\end{equation}
First take $S=e_he_k^\top+e_ke_h^\top$. By Lemma~\ref{lem:blockInvariance} for $(E,K_-)$, the expectation of the bounded continuous function $F/(ka)$ of $(E,K_-)$ is constant along the rotation of $Y_-$. Its derivative at $t=0$ is the sum of $\EE\,\mathcal D_SF$ and the expectation of $\alpha/(ka)$ times the derivative of $F$ under conjugation of the regularized matrices by $\ee^{sJ_0}$. Since $\alpha/(ka)$ depends only on $E$, the latter expectation vanishes by Lemma~\ref{lem:blockInvariance} for $(E,K_+)$, which gives \eqref{eqn:rotationIdentity} for this $S$. Applying this to $F$ composed with the conjugation of the regularized matrices by $O\in O(k)$, and using the invariance of $(E,K_+)$ once more, we obtain \eqref{eqn:rotationIdentity} for $OSO^\top$. These matrices span the real traceless symmetric matrices, and \eqref{eqn:rotationIdentity} follows by linearity.

\subsection{The finite-dimensional loop equations.\ }\label{sec:finiteHierarchy}
Fix $r\ge1$, and write $\boldsymbol w=(w_1,\ldots,w_r)$ and $w=w_1$. For a function $g$, let
$P(g)\deq \prod_{j=2}^r g(w_j)$ and $P_j(g)\deq \prod_{2\le \ell\le r,\,\ell\ne j}g(w_\ell)$, where empty products are one, and define
\begin{equation}\label{eqn:loopOperator}
 L_r(g;\boldsymbol w)\deq \big(1+g(w)^2+g'(w)\big)P(g)
 +2\sum_{j=2}^r P_j(g)\,\partial_{w_j}\frac{g(w)-g(w_j)}{w-w_j}.
\end{equation}
At $w_j=w$, the derivative of the divided difference is $g''(w)/2$.

\begin{proposition}\label{prop:sampledHierarchy}
Fix $r\ge1$ and a compact set $K\subset\CC\setminus\RR$, and write $M \equiv M(\boldsymbol w) \deq \max_j|t_k(w_j)|$. Then
\begin{equation}\label{eqn:sampledHierarchy}
 \big|\EE L_r(t_k;\boldsymbol w)\big|\le \frac{C_{K,r}}k\big(1+\EE M^{r+1}\big)
     +{\rm o}_{N\to\infty;k}(1),\qquad\boldsymbol w\in K^r.
\end{equation}
Here $C_{K,r}$ does not depend on $k$, and ${\rm o}_{N\to\infty;k}(1)$ denotes a quantity that, for each fixed $k$, tends to zero as $N\to\infty$, uniformly in $\boldsymbol w\in K^r$.
\end{proposition}
\begin{proof}
Let $\mathcal B$ be an orthonormal basis of the real traceless symmetric $k\times k$ matrices for the inner product $\tr(XY)$. Since the orthogonal projection onto this space maps $X$ to $(X+X^\top)/2-k^{-1}(\tr X)I_k$, we have
\[
 \sum_{S\in\mathcal B}S_{ij}S_{\ell m}
 =\tfrac12(\delta_{i\ell}\delta_{jm}+\delta_{im}\delta_{j\ell})-k^{-1}\delta_{ij}\delta_{\ell m}.
\]
Hence, for complex symmetric $X,Y$,
\begin{align*}
 \sum_{S\in\mathcal B}\tr(SXSX)
   &=\tfrac12(\tr X)^2+(\tfrac12-k^{-1})\tr X^2,\\
 \sum_{S\in\mathcal B}\tr(SX)\tr(SY)
   &=\tr(XY)-k^{-1}(\tr X)(\tr Y).
\end{align*}
Write $Q_v=R_v^2+k^{-2}D_v^2$ and $c_k=1-2/k$, and note that $t_k'(w)=\tr R_w^2$ and $\mathcal D_S t_k(v)=\tr(SQ_v)$. Applying \eqref{eqn:rotationIdentity} to $F=\tr(SR_w)P(t_k)$, summing over $S\in\mathcal B$ and multiplying by two, we obtain, in every limiting law at fixed $k$,
\[
\begin{aligned}
 0={}&\EE\Big[\big\{t_k(w)^2+c_k t_k'(w)+k^{-2}\big((\tr D_w)^2+c_k\tr D_w^2\big)\big\}P(t_k)\Big]\\
 &+2\sum_{j=2}^r\EE\Big[\big\{\tr(R_w Q_{w_j})-k^{-1}t_k(w)\tr Q_{w_j}\big\}P_j(t_k)\Big].
\end{aligned}
\]
The identities
\[
 \tr D_w=k+wt_k(w),\qquad\quad
 \tr(R_wR_v^2)=\partial_v\frac{t_k(w)-t_k(v)}{w-v}
\]
give the constant and the mixed derivative in \eqref{eqn:loopOperator}. To estimate the remaining terms, note that $R_v$ is normal with eigenvalues $u/(1-vu)$, $u\in\operatorname{spec}(A_k)$, because $A_k$ is real symmetric. Since $|u/(1-vu)|^2=\im(u/(1-vu))/\im v$, we get $\tr(R_v^*R_v)=\im t_k(v)/\im v$. Together with $\|R_w\|\le|\im w|^{-1}$ and $\|D_w\|\le1+|w|/|\im w|$, this gives, for $v,w\in K$,
\[
 |\tr R_v^2| \le C_K|t_k(v)|,\qquad |\tr Q_v|\le C_K\big(|t_k(v)|+k^{-1}\big), \qquad |\tr D_w^2|+|\tr(R_wD_v^2)|\le C_K k.
\]
Hence, in every limiting law at fixed $k$,
\[
 \big|\EE L_r(t_k;\boldsymbol w)\big|\le \frac{C_{K,r}}k\big(1+\EE M^{r+1}\big),\qquad\boldsymbol w\in K^r.
\]

It remains to deduce \eqref{eqn:sampledHierarchy} for the original law, uniformly in $\boldsymbol w$. Fix $k$ and choose $\boldsymbol w_N\in K^r$ at which the excess $|\EE L_r(t_k;\boldsymbol w)|-C_{K,r}k^{-1}(1+\EE M(\boldsymbol w)^{r+1})$ is within $1/N$ of its supremum over $K^r$. Along a subsequence realizing the limit superior of these suprema, by compactness of $K^r$ and tightness of $(E,K_-,K_+)$, we may pass to a further subsequence along which $\boldsymbol w_N\to\boldsymbol w\in K^r$ and the triple converges in law. Since $L_r(t_k;\boldsymbol w)$ and $M(\boldsymbol w)$ are bounded and jointly continuous functions of $\boldsymbol w$ and $(E,K_+)$, their expectations converge to those of the limiting law at $\boldsymbol w$, where the excess is at most zero. This proves \eqref{eqn:sampledHierarchy}.
\end{proof}

\section{Proof of bulk universality}\label{sec:universality}
We pass from the loop equations for the sampled vertices to those for the eigenvalues of
the graph. We first bound the moments of the sampled trace at a single point $\ii$. To pass from $\ii$ to any $w\notin\RR$, write $t_k$ as a sum over its
real poles $x$, counted with multiplicity. Then
\[
 t_k(w)-t_k(\ii)
 =(w-\ii)\sum_x\frac{1}{(x-w)(x-\ii)},\qquad
 \im t_k(\ii)=\sum_x\frac{1}{1+x^2}.
\]
For $w$ in a compact set $K\subset\mathbb C\setminus\RR$, the ratio
$|x-\ii|/|x-w|$ is uniformly bounded. Hence
\[|t_k(w)-t_k(\ii)|\le C_K\im t_k(\ii),\] so the moment bounds at $\ii$
hold uniformly on $K$.

\begin{lemma}\label{lem:sampledMoments}
For each $b>0$, we have
\begin{equation}\label{eqn:sampledMoments}
 \sup_{k\ge2}\limsup_{N\to\infty}\EE|t_k(\ii)|^b<\infty .
\end{equation}
\end{lemma}
\begin{proof}
Following \cite[(2.15)--(2.18)]{BouHua2026}, we evaluate the loop equations
at $\ii$ and $-\ii$. Fix $m\ge2$ and take $r=2m-1$
in \eqref{eqn:sampledHierarchy}. Set $w_1=\ii$ and take $m-2$ of the other arguments equal to $\ii$ and the
remaining $m$ equal to $-\ii$. If $T=t_k(\ii)$, then $t_k(-\ii)=\overline T$, so the quadratic
term in \eqref{eqn:loopOperator} is exactly $|T|^{2m}$. Each pole $x$ contributes $(x-\ii)^{-2}$ to
$t_k'(\ii)$ and $(x-\ii)^{-1}(x-w_j)^{-2}$ to the differentiated divided difference. We conclude that
\[
 \EE|T|^{2m}\le C_m(1+\EE|T|^{2m-1})+
     \frac{C_m}k(1+\EE|T|^{2m})+{\rm o}_{N\to\infty;k}(1).
\]
For $k\ge2C_m$ we absorb the last moment into the left-hand side and apply Young's inequality.
For the finitely many smaller $k$, the pole expansion gives $|T|\le k$. This proves
\eqref{eqn:sampledMoments} for all even exponents $2m\ge4$, hence for every $b>0$.
\end{proof}

\begin{proposition}[Loop equations for the graph]\label{prop:graphHierarchy}
There are deterministic $M_N\uparrow\infty$ such that the events $\Om_N=\{|s_N(\ii)|\le M_N\}$
have probability tending to one and, for every integer $r\ge1$ and compact $K\subset\CC\setminus\RR$,
\begin{equation}\label{eqn:graphHierarchy}
 \lim_{N\to\infty}\sup_{\boldsymbol w\in K^r}
 \big|\EE\big[\one_{\Om_N} L_r(s_N;\boldsymbol w)\big]\big|=0.
\end{equation}
\end{proposition}
\begin{proof}
For either $g=s_N$ or $g=t_k$, the imaginary part of $g(\ii)$ is the sum of $(1+x^2)^{-1}$
over its poles, counted with multiplicity. On each compact $K\subset\CC\setminus\RR$, the
difference of the kernels at $w$ and $\ii$, the derivative at $w$, and the differentiated divided
difference at $w,v$ are all bounded by $C_K/(1+x^2)$. Thus
\[
 \sup_{w\in K}|g(w)-g(\ii)|+\sup_{w\in K}|g'(w)|
 +\sup_{w,v\in K}\left|\partial_v\frac{g(w)-g(v)}{w-v}\right|\le C_K\im g(\ii).
\]
In particular, the supremum of $|L_r(g;\boldsymbol w)|$ on $K^r$ is at most
$C_{K,r}(1+|g(\ii)|^{r+1})$.

By \eqref{eqn:traceApproximation}, \eqref{eqn:sampledHierarchy} and \eqref{eqn:sampledMoments}, we may choose $k=k(N)\to\infty$
sufficiently slowly that $t=t_{k(N)}$ satisfies
\[
 \begin{gathered}
 t-s_N\to0\quad\text{locally uniformly in probability},\\
 \sup_N\EE|t(\ii)|^b<\infty,\qquad
 \sup_{\boldsymbol w\in K^r}|\EE L_r(t;\boldsymbol w)|\to0.
 \end{gathered}
\]
In particular
$s_N(\ii)$ is tight. Cauchy's formula, applied on slightly larger compact sets, gives convergence
of the derivatives and the differentiated divided differences of $t-s_N$, including coinciding
arguments. All other factors in \eqref{eqn:loopOperator} are tight uniformly on $K$, so
\[
 \sup_{\boldsymbol w\in K^r}|L_r(s_N;\boldsymbol w)-L_r(t;\boldsymbol w)|
 \to 0\quad\text{in probability}.
\]

Fix $M$ and let $A_M=\{|s_N(\ii)|\le M\}$. On this event the loop expression for $s_N$ is bounded
by $C_{K,r}(1+M^{r+1})$. The supremum of the loop expression for $t$ is bounded in $L^2$,
uniformly in $N$. The last convergence therefore holds in $L^1$ after multiplication by
$\one_{A_M}$. By Cauchy--Schwarz, restricting the expectation for $t$ to $A_M$ costs at most
$C_{K,r}\PP(A_M^c)^{1/2}$, so we have proved
\[
 \lim_{M\to\infty}\limsup_{N\to\infty}\sup_{\boldsymbol w\in K^r}
 \big|\EE\big[\one_{A_M}L_r(s_N;\boldsymbol w)\big]\big|=0,
\]
which implies \eqref{eqn:graphHierarchy}.
\end{proof}

\begin{proof}[Proof of Theorem~\ref{thm:main}]
By \eqref{eqn:microscopicTrace}, $s_N$ is a real constant plus $\sum_{\nu=1}^N(x_\nu-w)^{-1}$. It maps the
upper half-plane into itself, and its representing measure is $\Xi_{N,E}$, with each eigenvalue
counted according to its multiplicity. This is a particle-generated Nevanlinna function in the
terminology of \cite[Definition 1.3]{BouHua2026}. For each $N$ and $w\notin\RR$, we have
\[
 |s_N(w)|\le\sup_{e\in I}\frac{|e|}{2a(e)}+\frac{N}{|\im w|},
\]
so it has moments of every order. For $\beta=1$, the left-hand side of the approximate loop
equation \cite[Eq.~(1.4)]{BouHua2026} is the absolute value of the expectation in \eqref{eqn:graphHierarchy}. The allowed error
there is ${\rm o}(1)$ times a quantity at least one. Proposition~\ref{prop:graphHierarchy} therefore verifies
the hypothesis of \cite[Theorem 1.9]{BouHua2026}, which gives vague convergence in law of $\Xi_{N,E}$
to $\mathrm{Sine}_1$.

To recover the joint law, take $\chi\in C(I)$ nonnegative with
$c_\chi=\int_I \chi(e)f(e)\,\dd e>0$. The preceding proof applies to the bounded
energy density $\chi f/c_\chi$. Thus, for every bounded continuous function $F$ of a
locally finite point measure,
\[
 \EE\big[\chi(E)F(\Xi_{N,E})\big]\to c_\chi\,\EE F(\Xi).
\]
If $c_\chi=0$, both sides vanish. Taking differences gives the same identity
for real $\chi\in C(I)$, from which the conclusion follows.
\end{proof}

\begin{remark}\label{rem:GiantComp}
To deduce GOE universality for the giant component of $\mathbb{G}(N,p)$
from that of the full graph, denote by $V\subset\{1,\ldots,N\}$
the (random) index set of eigenvalues associated with the giant
component, so that $\EE|V^c|={\rm o}(N)$ as $d\to\infty$. Denote by
$\Xi_{N,E}^{\rm giant}$ the point process in \eqref{eqn:localProcess}
with the sum restricted to $\nu\in V$. For any fixed $R>0$, we have
\[
 \PP\Bigl(\Xi_{N,E}^{\rm giant}\big|_{[-R,R]}
       \ne \Xi_{N,E}\big|_{[-R,R]}\Bigr)
 \leq \EE\sum_{\nu\in V^c}\one_{Na(E)|\lambda_\nu-E|\leq R}
 \leq \frac{C_R}{N}\EE|V^c|={\rm o}(1),
\]
where the second inequality follows by conditioning on $H$, since
$f$ is bounded and $\inf_I a>0$. The claim follows from the definition
of the vague topology.
\end{remark}

\end{document}